\documentclass[11pt,a4paper]{article}
\usepackage[T1]{fontenc}
\usepackage[utf8]{inputenc}
\usepackage{lmodern}
\usepackage[margin=2.6cm]{geometry}
\usepackage{amsmath,amssymb,amsthm,mathtools}
\usepackage{enumitem}
\usepackage{booktabs}
\usepackage{microtype}
\usepackage{xcolor}
\usepackage{cite}
\usepackage[hidelinks]{hyperref}
\usepackage{authblk}

\allowdisplaybreaks[2]
\numberwithin{equation}{section}
\newtheorem{theorem}{Theorem}[section]
\newtheorem{corollary}[theorem]{Corollary}
\newtheorem{lemma}[theorem]{Lemma}
\newtheorem{prop}[theorem]{Proposition}
\theoremstyle{remark}
\newtheorem{remark}[theorem]{Remark}

\DeclareMathOperator{\tr}{tr}
\DeclareMathOperator{\diag}{diag}
\DeclareMathOperator{\sgn}{sign}
\DeclareMathOperator{\dist}{dist}
\DeclareMathOperator{\pen}{pen}
\newcommand{\RR}{\mathbb{R}}
\newcommand{\QQ}{\mathbb{Q}}
\newcommand{\cO}{\mathcal{O}}
\newcommand{\cE}{\mathcal{E}}
\newcommand{\cN}{\mathcal{N}}
\newcommand{\emstep}[1]{\par\smallskip\noindent\emph{#1}\enspace}

\title{A rank-one linear term makes orthogonal trace minimization NP-hard}
\author[1]{Yilin Chen}
\author[1]{Yong Xia}
\affil[1]{School of Mathematical Sciences, Beihang University, Beijing, China}

\begin{document}
\maketitle 

\begin{abstract}
Minimizing \(\operatorname{tr}(AXBX^\top)\) over the orthogonal group admits a closed-form solution for symmetric \(A\) and \(B\). We prove that adding a rank-one linear term makes the problem NP-hard, even when \(A\) and \(B\) are rational diagonal matrices with simple spectra. It follows that orthogonal trace minimization with the single constraint \(X_{11}=1\) is NP-hard, as is the orthogonal relaxation of the quadratic assignment problem that retains the row-sum equations.
\end{abstract}



\section{Introduction}

Let \(H,K\in\RR^{n\times n}\) be symmetric. The minimum of \(\tr(HYKY^\top)\) over
the orthogonal group \(O(n)\) is attained by pairing the eigenvalues of \(H\) and \(K\) in opposite order~\cite{HW53,Theobald75}.
We study the effect of a rank-one linear perturbation on this spectral optimization problem:
\begin{equation}
 \min_{Y\in O(n)}\ \tr(HYKY^\top)+2a^\top Yb.
 \label{eq:P}
\end{equation}
The coefficient matrix of \(a^\top Yb\) is \(ab^\top\), which has rank at most one. The linear term alone has minimum \(-2\|a\|\,\|b\|\) over \(O(n)\).
Thus each of the two terms of \eqref{eq:P} is easy to minimize on its own, and any difficulty comes from the fact that both depend on the same orthogonal matrix \(Y\).
We ask whether a perturbation of rank one already
suffices to make global minimization NP-hard.

This problem arises naturally from a continuous relaxation of the symmetric quadratic assignment problem (QAP),
in which \(\tr(AXBX^\top)\) is minimized over the \(n\times n\) permutation matrices \(X\) for given symmetric matrices \(A\) and \(B\)~\cite{KB57}.
A permutation matrix is an entrywise nonnegative orthogonal matrix that fixes the all-ones vector \(e\).
Dropping entrywise nonnegativity gives the relaxation
\begin{equation}
 \min\bigl\{\tr(AXBX^\top):X\in O(n),\ Xe=e\bigr\}.
 \label{eq:OE}
\end{equation}
Hadley, Rendl, and Wolkowicz (1992)~\cite{HRW92} showed how to eliminate the constraint \(Xe=e\) by restricting \(X\) to \(e^\perp\).
In these coordinates, the objective becomes, up to an additive constant,
\(\tr(HYKY^\top)+2a^\top Yb\) on \(O(n-1)\).
The vectors \(a\) and \(b\) describe how \(A\) and \(B\) couple the fixed direction \(e\) to its orthogonal complement.
Thus retaining the row-sum equations in the orthogonal relaxation gives rise precisely to the rank-one perturbation studied here.

The block formula behind this reduction also yields a second source of \eqref{eq:P}.
Let \(q\in\RR^n\) be a unit vector and let \(P=[q,V]\) be an orthogonal matrix. For \(X\in O(n)\),
\[
 Xq=q\quad\Longleftrightarrow\quad
 P^\top XP=\begin{pmatrix}1&0\\0&Y\end{pmatrix},\qquad Y\in O(n-1),
\]
since the first column of the orthogonal matrix \(P^\top XP\) is \(P^\top Xq\), and an orthogonal matrix whose first column is the first unit vector has the first unit vector as its first row as well.
Write
\[
 P^\top AP=\begin{pmatrix}\alpha&a^\top\\ a&H\end{pmatrix},\qquad
 P^\top BP=\begin{pmatrix}\beta&b^\top\\ b&K\end{pmatrix},\qquad H,K\in\RR^{(n-1)\times(n-1)}.
\]
If \(Xq=q\), then
\begin{equation}
 \tr(AXBX^\top)=\alpha\beta+\tr(HYKY^\top)+2a^\top Yb .
 \label{eq:fix}
\end{equation}
For \(q=e/\sqrt n\), this is the reduction of~\cite{HRW92}. In this case \(a=V^\top Aq\) and \(b=V^\top Bq\); since \(V^\top q=0\), the linear term vanishes when \(A\) or \(B\) has constant row sums, and then \eqref{eq:OE} is again solved by sorting eigenvalues.
For the first unit vector \(q=e_1\) and \(P=I\), orthogonality gives \(X_{11}=1\) if and only if \(Xe_1=e_1\); in this case \(\alpha=A_{11}\), \(\beta=B_{11}\), and \(H\), \(K\), \(a\), \(b\) are submatrices of \(A\) and \(B\), so that they can be chosen arbitrarily and rational data remain rational.

The constraint \(X_{11}=1\) arises in branch-and-bound methods for the QAP, whose branching steps typically assign one facility to one location~\cite{Gil62,Law63,BCPP98}.
If facility~1 is assigned to location~1, minimizing \(\tr(AXBX^\top)\) over \(O(n)\) turns into the \emph{fixed-entry problem}
\begin{equation}
 \min\bigl\{\tr(AXBX^\top):X\in O(n),\ X_{11}=1\bigr\}.
 \label{eq:fixprob}
\end{equation}
By \eqref{eq:fix} with \(q=e_1\), the fixed-entry problem \eqref{eq:fixprob} is, up to the constant \(A_{11}B_{11}\), problem \eqref{eq:P} with \(n-1\) in place of \(n\),
and every instance of \eqref{eq:P} arises in this way.

The QAP in Koopmans--Beckmann form~\cite{KB57,BCPP98,LABHQ07} is NP-hard, even to approximate within any constant factor~\cite{SG76}.
Its lower bounds range from the Gilmore--Lawler bound~\cite{Gil62,Law63,Xia08b} to bounds based on continuous relaxations~\cite{Ans00,AB01,Ans03};
the latter made it possible to solve the instance nug30 of QAPLIB~\cite{BKR97,ABGL02}, and continuous relaxations are also used in graph matching~\cite{Ume88,ZBV09,LFFVPS16}.
Each such relaxation drops some of the conditions that define a permutation matrix. Following~\cite{HRW92}, we write the set of permutation matrices as \(\Pi=\cO\cap\cE\cap\cN\), where \(\cO=O(n)\), \(\cE\) is the set of matrices with all row and column sums equal to one, and \(\cN\) is the set of entrywise nonnegative matrices; in fact, \(\cO\cap\cN=\Pi\)~\cite{WY13}.
Table~\ref{tab:status} lists the complexity of minimizing \(\tr(AXBX^\top)\) over these sets.
We call the problem over \(\cO\) the \emph{orthogonal relaxation} and the problem over \(\cE\cap\cN\) the \emph{doubly stochastic relaxation}; the problem over \(\cO\cap\cE\) is the relaxation \eqref{eq:OE}.
In the orthogonal relaxation, the minimum is again attained by pairing the eigenvalues of \(A\) and \(B\) in opposite order~\cite{FBR87,RW92}; the orthogonal relaxation is a standard example of hidden convexity~\cite{ZKRW98,AW00,ACWY99,Xia11,Xia13,Xia20}.
The doubly stochastic relaxation is NP-hard: after diagonal shifts of \(A\) and \(B\), the objective is concave on \(\cE\cap\cN\) and changes by the same constant at every permutation matrix, so its minimum is attained at a permutation matrix; the same observation is used for graph matching in~\cite{ZBV09}.

\begin{table}[ht]
\centering
\begin{tabular}{@{}lll@{}}
\toprule
Feasible set & \(\min\tr(AXBX^\top)\) & Reference\\
\midrule
\(\cO\) (orthogonal relaxation) & closed form & \cite{FBR87,RW92}\\
\(\cE\cap\cN\) (doubly stochastic relaxation) & NP-hard & \cite{SG76}, by concavity\\
\(\cO\cap\cE\) (relaxation \eqref{eq:OE}) & NP-hard & Corollary~\ref{cor:OE}\\
\(\cO\cap\cN=\Pi=\cO\cap\cE\cap\cN\) (the QAP) & NP-hard & \cite{SG76}\\
\bottomrule
\end{tabular}
\caption{Complexity of minimizing \(\tr(AXBX^\top)\) over \(\Pi\) and its relaxations, for symmetric rational \(A\) and \(B\).}
\label{tab:status}
\end{table}

Before this paper, the entry for the relaxation \eqref{eq:OE} in Table~\ref{tab:status} was missing.
By \eqref{eq:fix} with \(q=e/\sqrt n\), the relaxation \eqref{eq:OE} becomes, up to an additive constant, problem \eqref{eq:P} with \(n-1\) in place of \(n\).
The eigenvalue bounds~\cite{FBR87,RW92,HRW92} treat the quadratic term and the linear term of \eqref{eq:P} separately, and neither the stronger bounds~\cite{Ans00,AB01,Xia08,XG15,Xia13} nor the semidefinite relaxations~\cite{ZKRW98,DW09,dKS10} give the optimal value of \eqref{eq:OE}.
The obstacle is the linear term \(2a^\top Yb\): in 1999, Anstreicher et al.~\cite{ACWY99} wrote that an analysis of the case with a linear term ``has so far been impossible'', and the strong duality theorem of~\cite[Section~6]{AW00} does not extend to this case~\cite{Wol02}.
NP-hardness is known only for problems more general than \eqref{eq:P}: for quadratic objectives over Stiefel manifolds, which include \(O(n)\) as a special case~\cite[Theorem~3.1]{LLT26}, and for cubic objectives over \(O(n)\)~\cite[Theorem~7.2]{LLY25};
semidefinite relaxation gives approximation guarantees for certain classes of such problems~\cite{Nem07,So09}.
Nemirovski~\cite[Section~4.1]{Nem07} states without proof that the general inhomogeneous orthogonal relaxation of the QAP~\cite{Wol00}, in which an arbitrary linear term is added to \(\tr(AXBX^\top)\), is NP-hard; problem \eqref{eq:P} is the special case in which this linear term has rank one.
Hardness of these more general problems does not imply hardness of \eqref{eq:P}, whose quadratic part alone is minimized by sorting eigenvalues.

In this paper, we show that adding a rank-one linear term makes orthogonal
trace minimization NP-hard, even when the two quadratic factors
are diagonal with simple spectra.

\begin{theorem}\label{thm:main}
Given rational diagonal matrices \(H,K\in\QQ^{n\times n}\),
nonzero vectors \(a,b\in\QQ^n\), and a threshold \(\tau\in\QQ\),
it is NP-hard to decide whether
\[
  \min_{Y\in O(n)}
  \bigl\{\tr(HYKY^\top)+2a^\top Yb\bigr\}\le \tau,
\]
even when the diagonal entries of each of \(H\) and \(K\) are
pairwise distinct. The rational data are encoded in binary.
\end{theorem}

Theorem~\ref{thm:main} yields the following result for orthogonal
trace minimization with one fixed entry.

\begin{corollary}\label{cor:fixed}
Given rational symmetric matrices \(A,B\in\QQ^{n\times n}\)
and a threshold \(\tau\in\QQ\), it is NP-hard to decide whether
\[
  \min\bigl\{\tr(AXBX^\top):X\in O(n),\ X_{11}=1\bigr\}
  \le \tau.
\]
\end{corollary}

Using the change of coordinates of~\cite{HRW92} and a padding
argument that preserves rationality (Lemma~\ref{lem:padding}),
we obtain the corresponding result for the orthogonal QAP
relaxation that retains the row-sum equations.

\begin{corollary}\label{cor:OE}
Given rational symmetric matrices \(A,B\in\QQ^{n\times n}\)
and a threshold \(\tau\in\QQ\), it is NP-hard to decide whether
\[
  \min\bigl\{\tr(AXBX^\top):X\in O(n),\ Xe=e\bigr\}
  \le \tau,
\]
where \(e\in\RR^n\) is the all-ones vector.
\end{corollary}

Corollary~\ref{cor:OE} establishes the hardness result in the
third row of Table~\ref{tab:status}.

The proof reduces \textsc{Partition}~\cite{Karp72,GJ79} to a sign
optimization problem with inverse-square interactions, and then
to orthogonal trace minimization with a rank-one linear term.
Section~\ref{sec:route} outlines the reduction,
Sections~\ref{sec:points}--\ref{sec:composition} prove the main theorem,
and Section~\ref{sec:fixed} establishes the corollaries.
Section~\ref{sec:conclusion} discusses the Lean~4 formalization and
the open questions of strong NP-hardness and membership in NP.

\section{The decision problems and the scheme of the reduction}\label{sec:route}
Throughout, \(I_n\) is the identity matrix of order \(n\), and \(O(n)\) is the set of real \(n\times n\) matrices \(Y\) with \(Y^\top Y=I_n\).
We denote the objective of \eqref{eq:P} by
\[
 f(Y)=\tr(HYKY^\top)+2a^\top Yb .
\]
The set \(O(n)\) is compact and \(f\) is continuous, so the minimum in \eqref{eq:P} is attained.
The term \(2a^\top Yb=2\sum_{p,p'}a_pb_{p'}Y_{pp'}\) is linear in the entries of \(Y\).
The coefficient matrix of \(a^\top Yb\) is \(ab^\top\), which has rank at most one.
We ask how difficult it is, under this rank restriction, to decide whether the minimum of the full objective is at most a given threshold.
In the decision problem for \eqref{eq:P}, the input consists of two rational diagonal matrices \(H,K\) of order \(n\),
two rational vectors \(a,b\in\QQ^n\) and a rational number \(\tau\), and the question is whether \(\min_{Y\in O(n)}f(Y)\le\tau\).

The size of an instance is the number of binary digits needed to write the numerators and denominators of all its rational data;
polynomial-time reductions and NP-hardness are understood in the usual sense~\cite{GJ79}.

The proof is a reduction from the NP-complete problem \textsc{Partition}~\cite{Karp72}, \cite[problem SP12]{GJ79}:
given \(m\) positive integers \(w_1,\ldots,w_m\), decide whether there is
\(s=(s_1,\ldots,s_m)\), with every \(s_i\) equal to \(1\) or \(-1\), such that \(\sum_{i=1}^m w_is_i=0\),
that is, whether the integers can be split into two groups with equal sums.
If such an \(s\) exists, we say that \emph{a partition exists}.
If \(m=1\), no partition exists, and the reduction outputs a fixed instance whose answer is ``no''; from now on \(m\ge2\),
and we write \(W=\sum_iw_i\) and \(\operatorname{len}(w)\) for the total number of binary digits of \(w_1,\ldots,w_m\), that is, the size of the input.

As an intermediate problem we use the following sign problem on the real line.
Its data are \(N\) pairwise distinct rational numbers \(t_1,\ldots,t_N\), the \emph{positions},
and \(N\) positive rational numbers \(u_1,\ldots,u_N\), the \emph{weights}; a position together with its weight is called a \emph{point}.
A \emph{sign vector} \(\sigma=(\sigma_1,\ldots,\sigma_N)\) assigns each point a \emph{sign} \(\sigma_\alpha\in\{-1,+1\}\).
For a fixed \(\sigma\), summing the contributions of all unordered pairs of distinct points gives its \emph{energy} \(E(\sigma)\).
The minimum of \(E(\sigma)\) over all sign vectors is denoted by \(E_*\). Thus
\begin{equation}
 E(\sigma)=\sum_{1\le\alpha<\beta\le N}
 \frac{u_\alpha u_\beta}{(t_\alpha-t_\beta)^2}\,\sigma_\alpha\sigma_\beta ,
 \qquad E_*=\min_{\sigma\in\{-1,1\}^N}E(\sigma).
 \label{eq:signenergy}
\end{equation}
The one-dimensional sign problem in \eqref{eq:signenergy} asks for a choice of signs for the \(N\) points on the real line that minimizes \(E(\sigma)\).
Form the complete graph on these points and give edge \(\{\alpha,\beta\}\) weight \(u_\alpha u_\beta/(t_\alpha-t_\beta)^2\).
Label the two sides of a cut by opposite signs. Then \(\sigma_\alpha\sigma_\beta=-1\) precisely when edge \(\{\alpha,\beta\}\) crosses the cut.
By \eqref{eq:signenergy}, \(E(\sigma)\) is the total edge weight minus twice the weight of the cut.
Since the total edge weight is fixed, minimizing \(E(\sigma)\) is equivalent to partitioning the vertices into two sets so as to maximize the weight of the edges between them, that is, to solving weighted \textsc{Max-Cut} on this complete graph.
The NP-completeness of the decision version of weighted \textsc{Max-Cut} for general weights~\cite{Karp72} does not by itself imply NP-hardness for these particular weights.
Section~\ref{sec:points} proves this by a reduction from \textsc{Partition}.

The reduction consists of two steps.
The first step (Section~\ref{sec:points}) constructs from \(w_1,\ldots,w_m\) the points of a sign problem
and two rational numbers \(\theta\) and \(\delta>0\) such that
\begin{equation}
 \text{a partition exists}\ \Longrightarrow\ E_*\le\theta-\delta,
 \qquad
 \text{no partition exists}\ \Longrightarrow\ E_*\ge\theta+\delta .
 \label{eq:gap}
\end{equation}
The second step (Sections~\ref{sec:bridge} and~\ref{sec:composition}) constructs from these points and from
\(\theta,\delta\) an instance of the decision problem for \eqref{eq:P}, with threshold \(\tau\), whose minimum is at most \(\tau\) if \(E_*\le\theta-\delta\)
and greater than \(\tau\) if \(E_*\ge\theta+\delta\).

\section{First step: from Partition to the sign problem}\label{sec:points}
In this section we construct from \(w_1,\ldots,w_m\) the points of a sign problem and the numbers \(\theta\) and \(\delta\) of \eqref{eq:gap}.
Every integer \(w_i\) is represented by a \emph{cluster} of \(k+1\) points, where \(k=4m\).
The terms of the energy \eqref{eq:signenergy} with both points in the \(i\)th cluster form the \emph{internal energy} of this cluster,
and the terms with one point in the \(i\)th cluster and the other in the \(l\)th cluster (\(i\ne l\)) form the \emph{interaction energy} of the clusters \(i\) and \(l\).
Clearly, the total energy \(E(\sigma)\) is the sum of the internal energies of all clusters and the interaction energies of all cluster pairs \(i<l\).

We prove two facts. First, in any sign vector that minimizes the total energy, the signs in each cluster follow one of two patterns. We write \(s_i=\pm1\) to indicate which pattern occurs in cluster \(i\).
Reversing all signs in a cluster interchanges the two patterns, so they have the same internal energy (Section~\ref{subsec:lock}).
Second, when each cluster follows one of these two patterns, the interaction energy of clusters \(i\) and \(l\), for any \(i<l\), is approximately \(c\,w_iw_ls_is_l\), where \(c\) is a constant common to all cluster pairs (Section~\ref{subsec:equal}).
Summing these interaction energies over all cluster pairs and adding the internal energies of the clusters gives a total energy that is approximately an affine function of \((\sum_i w_i s_i)^2\).
We bound the difference between the total energy and the value of this function and show that the minimum energy \(E_*\) determines whether a partition exists (Section~\ref{subsec:threshold}).

\subsection{Positions and weights}
Recall that \(W=\sum_{i=1}^m w_i\) is the sum of the input integers. Set
\begin{equation}
 k=4m,\qquad h=\frac{1}{2^{k+3}\,W\,k!}.
 \label{eq:kh}
\end{equation}
For \(i=1,\ldots,m\) and \(j=0,\ldots,k\) put
\begin{equation}
 \begin{gathered}
 d_j=(-1)^j\binom{k}{j},\qquad r_j=1+jh,\qquad c_i=h^{-4i},\\
 t_{ij}=c_ir_j,\qquad P_{ij}=d_j\Bigl(c_i^2+\frac1{r_j}\Bigr),\qquad u_{ij}=w_i\,|P_{ij}|.
 \end{gathered}
 \label{eq:points}
\end{equation}
We denote the \(j\)th point of cluster \(i\) by \((i,j)\), its position by \(t_{ij}\), and its sign by \(\sigma_{ij}\).
Here \(P_{ij}\) is the signed coefficient used to construct the weight, and \(u_{ij}\) is the positive weight in \eqref{eq:signenergy}.
Since \(t_{ij}=c_i(1+jh)\), cluster \(i\) starts at \(c_i\) and consecutive points are spaced \(c_i h\) apart.
The \(i\)th cluster consists of the points \((i,0),\ldots,(i,k)\), and there are \(N=m(k+1)\) points in all.
For a nonzero real number \(x\), \(\sgn(x)\) is \(1\) if \(x>0\) and \(-1\) if \(x<0\).

A direct computation from \eqref{eq:kh} gives the following relations:
\begin{enumerate}[label=(h\arabic*)]
 \item \(kh\le1\), \(k!\,h^k\le1\), \(h^{-4}\ge4\);
 \item \(3\cdot4^k h^8\le\dfrac{1}{2(k!)^2}\);
 \item \(\dfrac1{h^2}=2^{2k+6}W^2(k!)^2\);
 \item \((k+2)\,2^{5k+8}h^8\le\dfrac{1}{4W^2}\).
\end{enumerate}
From \eqref{eq:points} and (h1) we obtain:
\begin{enumerate}[label=(\alph*)]
 \item \(1\le r_j\le2\); \(c_i\ge1\), \(c_{i+1}=h^{-4}c_i\ge4c_i\).
 \item The points of the \(i\)th cluster lie in \([c_i,2c_i]\), and \(2c_i<c_{i+1}\); hence all positions are pairwise distinct.
   If \(i<l\), every point of the \(i\)th cluster is at distance at least \(c_l-2c_i\ge c_l/2\) from every point of the \(l\)th cluster.
 \item \(P_{ij}\) has the same sign as \(d_j\). Hence \(u_{ij}>0\) and \(u_{ij}\,\sgn(d_j)=w_iP_{ij}\).
 \item \(\sum_j|d_j|=2^k\), and therefore \(\sum_j|P_{ij}|\le2^k(c_i^2+1)\le2^{k+1}c_i^2\).
\end{enumerate}
To see how these weights affect the sign patterns that minimize the total energy, consider the two terms in \(P_{ij}=c_i^2d_j+d_j/r_j\). The second term is at most \(c_i^{-2}=h^{8i}\) times the first in absolute value, so \(c_i^2d_j\) dominates. We use this leading term to estimate the energy within a cluster and the lower bound on distances between clusters to estimate their interactions. Together these estimates show that changing a single nonalternating cluster to an alternating pattern decreases its internal energy by more than the total possible increase in its interaction energy with the other clusters. The change therefore strictly decreases the total energy, so at any minimizer the signs in each cluster follow one of the two alternating patterns (Section~\ref{subsec:lock}).

In the alternating pattern with initial sign \(s_i\), we have \(\sigma_{ij}=s_i\sgn(d_j)\), so (c) gives \(u_{ij}\sigma_{ij}=w_i s_iP_{ij}\). Substituting this identity into \eqref{eq:signenergy} and summing over all pairs with one point in cluster \(i\) and the other in cluster \(\ell\), where \(i<\ell\), gives the interaction energy
\[
 w_iw_\ell s_i s_\ell
 \sum_{b=0}^{k}P_{\ell b}
 \sum_{j=0}^{k}\frac{P_{ij}}{(t_{\ell b}-t_{ij})^2}.
\]
Since \(t_{ij}/t_{\ell b}\le 2h^4\), we may approximate the distance \(t_{\ell b}-t_{ij}\) by \(t_{\ell b}\) when computing the leading term. For fixed \(b\), the inner summands then have the common denominator \(t_{\ell b}^2\), and the terms \(c_i^2d_j\) in their numerators cancel because \(\sum_jd_j=0\), leaving \(\sum_jd_j/r_j\). In Section~\ref{subsec:equal}, we sum over \(b\) and bound the error to show that the interaction energy has leading term \(c\,w_iw_\ell s_i s_\ell\), with the same constant \(c>0\) for every pair of clusters.

\subsection{Two sign patterns on every cluster}\label{subsec:lock}
Fix cluster \(i\) and set \(z_j=\sgn(d_j)\,\sigma_{ij}\). Since \(\sgn(d_j)=(-1)^j\), one of the two alternating patterns in Proposition~\ref{prop:lock} gives \(z_j=1\) for every \(j\), and the other gives \(z_j=-1\) for every \(j\).
We use the following sum-of-squares identity to compare the internal energy of these two patterns with that of any other sign pattern.
\begin{lemma}[A sum-of-squares identity]\label{lem:sos}
Let \(z=(z_0,\ldots,z_k)\) with every \(z_j\) equal to \(1\) or \(-1\). Let \(p\) be the interpolating polynomial of degree at most \(k\) satisfying \(p(j)=z_j\) for \(j=0,\ldots,k\). Let \(p'\) be the derivative of \(p\). Then
\begin{equation}
 \Lambda(z):=\sum_{0\le j<j'\le k}\frac{d_jd_{j'}\,(z_jz_{j'}-1)}{(j-j')^2}
 =\frac14\sum_{j=0}^k d_j^2\,p'(j)^2 .
 \label{eq:sos}
\end{equation}
If all components of \(z\) are equal, then \(\Lambda(z)=0\). If the components of \(z\) are not all equal, then \(\Lambda(z)\ge1/(k!)^2\).
\end{lemma}

\begin{proof}
For distinct nodes \(j\) and \(j'\), the identities \(z_j^2=z_{j'}^2=1\) and the interpolation conditions \(p(j)=z_j\) and \(p(j')=z_{j'}\) give
\[
 \frac{z_jz_{j'}-1}{(j-j')^2}
 =-\frac12\left(\frac{z_j-z_{j'}}{j-j'}\right)^2
 =-\frac12\left(\frac{p(j)-p(j')}{j-j'}\right)^2.
\]
The quotient in the last expression is the divided difference of \(p\) at \(j\) and \(j'\). For distinct real numbers \(x,y\), write
\[
 p[x,y]=\frac{p(x)-p(y)}{x-y}.
\]
To sum these squares with coefficients \(d_jd_{j'}\), we first prove
\begin{equation}
 \sum_{j=0}^k d_j\,j^{\ell}=0\qquad(0\le\ell\le k-1).
 \label{eq:moment}
\end{equation}
By the binomial theorem, \(\sum_jd_j\psi^j=(1-\psi)^k\) for every real \(\psi\).
Applying the operator \(\psi\,\frac{d}{d\psi}\) to both sides \(\ell\) times, we obtain \(\sum_jd_j\,j^\ell \psi^j\) on the left
and \((1-\psi)^{k-\ell}\) times a polynomial on the right, since each application lowers the exponent of \((1-\psi)\) by at most one.
As \(k-\ell\ge1\), the right-hand side vanishes at \(\psi=1\), and \eqref{eq:moment} follows.

Write \(p(x)=a_0+a_1x+\cdots+a_kx^k\). In \(p(x)-p(y)\), the constant terms cancel, and each term \(a_\ell x^\ell\) with \(\ell\ge1\) contributes \(a_\ell(x^\ell-y^\ell)\). Thus, for \(x\ne y\),
\[
 p[x,y]=\sum_{\ell=1}^k a_\ell\,\frac{x^\ell-y^\ell}{x-y}
       =\sum_{\ell=1}^k a_\ell\sum_{r=0}^{\ell-1}x^{\ell-1-r}y^r.
\]
The right-hand side is a polynomial in \(x,y\) of total degree at most \(k-1\). Setting \(y=x\) in this expression gives \(p[x,x]=\sum_{\ell=1}^k\ell a_\ell x^{\ell-1}=p'(x)\).
Hence every monomial \(x^\alpha y^\beta\) of \(p[x,y]^2\) satisfies \(\alpha+\beta\le2k-2\), so that \(\alpha\le k-1\) or \(\beta\le k-1\), and by \eqref{eq:moment}
\[
 \sum_{j=0}^k\sum_{j'=0}^k d_jd_{j'}\,j^\alpha j'^{\,\beta}
 =\Bigl(\sum_jd_j\,j^\alpha\Bigr)\Bigl(\sum_{j'}d_{j'}\,j'^{\,\beta}\Bigr)=0 .
\]
Summing over all monomials of \(p[x,y]^2\) gives
\begin{equation}
 \sum_{j=0}^k\sum_{j'=0}^k d_jd_{j'}\,p[j,j']^2=0 .
 \label{eq:doublesum}
\end{equation}

In \eqref{eq:doublesum}, the diagonal terms have \(p[j,j]=p'(j)\), and each pair of distinct nodes occurs twice. Using the identity for distinct nodes at the start of the proof gives
\[
 0=\sum_jd_j^2\,p'(j)^2+2\sum_{j<j'}d_jd_{j'}\,\frac{2(1-z_jz_{j'})}{(j-j')^2}
  =\sum_jd_j^2\,p'(j)^2-4\Lambda(z),
\]
which is \eqref{eq:sos}.

Finally, if all components of \(z\) are equal, then \(z_jz_{j'}-1=0\) for every pair, and \(\Lambda(z)=0\).
Conversely, if \(\Lambda(z)=0\), then by \eqref{eq:sos} and \(d_j\ne0\), the polynomial \(p'\) vanishes at \(k+1\) points;
the degree of \(p'\) is at most \(k-1\), so \(p'\equiv0\), \(p\) is constant, and all components of \(z\) are equal.
Thus \(\Lambda(z)>0\) if the components of \(z\) are not all equal.
Moreover, every difference \(j'-j\) (\(1\le j'-j\le k\)) divides \(k!\), so \((k!)^2\Lambda(z)\) is an integer, and therefore \(\Lambda(z)\ge1/(k!)^2\).
\end{proof}

\begin{prop}[Two sign patterns on every cluster]\label{prop:lock}
Let \(\sigma\) be any sign vector for which the energy \(E\) attains its minimum. Then for every \(i\) there is \(s_i\in\{-1,1\}\) such that
\(\sigma_{ij}=s_i\,\sgn(d_j)\) for \(j=0,\ldots,k\).
In other words, the signs on the \(i\)th cluster either coincide with the signs of \(d_0,\ldots,d_k\) (\(s_i=1\)) or are all opposite to them (\(s_i=-1\)).
\end{prop}

\begin{proof}
Fix \(i\) and put \(z_j=\sgn(d_j)\,\sigma_{ij}\). Suppose that the components of \(z\) are not all equal.
Change the signs on the \(i\)th cluster to \(\sigma'_{ij}=\sgn(d_j)\) (that is, replace \(z\) by the vector all of whose components are \(1\)), and leave the other clusters unchanged.
We show that the energy strictly decreases, which contradicts the minimality of \(\sigma\).

We first bound the decrease of the internal energy of the \(i\)th cluster.
By (c), \(u_{ij}\sigma_{ij}=w_iP_{ij}z_j\), and \(t_{ij}-t_{ij'}=c_ih\,(j-j')\). Hence the internal energy of the \(i\)th cluster is
\[
 E_i(z)=\sum_{j<j'}\frac{u_{ij}u_{ij'}\,\sigma_{ij}\sigma_{ij'}}{(t_{ij}-t_{ij'})^2}
 =\frac{w_i^2}{c_i^2h^2}\sum_{j<j'}\frac{P_{ij}P_{ij'}\,z_jz_{j'}}{(j-j')^2}.
\]
Write \(P_{ij}=c_i^2d_j(1+\varepsilon_j)\), where \(\varepsilon_j=1/(c_i^2r_j)\) and
\(0<\varepsilon_j\le c_i^{-2}\le h^8\). Then
\[
 E_i(z)-E_i(\mathbf 1)=\frac{w_i^2c_i^2}{h^2}
 \sum_{j<j'}\frac{d_jd_{j'}\,(1+\varepsilon_j)(1+\varepsilon_{j'})\,(z_jz_{j'}-1)}{(j-j')^2},
\]
where \(\mathbf 1\) denotes the vector all of whose components are \(1\).
Here \(|(1+\varepsilon_j)(1+\varepsilon_{j'})-1|\le3h^8\), \(|z_jz_{j'}-1|\le2\), \((j-j')^2\ge1\),
and \(2\sum_{j<j'}|d_jd_{j'}|\le(\sum_j|d_j|)^2=4^k\).
Hence replacing every \((1+\varepsilon_j)(1+\varepsilon_{j'})\) by \(1\) changes the sum by at most \(3\cdot4^kh^8\).
By Lemma~\ref{lem:sos} and (h2),
\[
 E_i(z)-E_i(\mathbf 1)\ \ge\ \frac{w_i^2c_i^2}{h^2}\Bigl(\Lambda(z)-3\cdot4^kh^8\Bigr)
 \ \ge\ \frac{w_i^2c_i^2}{h^2}\Bigl(\frac1{(k!)^2}-\frac1{2(k!)^2}\Bigr)
 =\frac{w_i^2c_i^2}{2(k!)^2h^2}.
\]

Next we bound the increase of the interaction energy of the \(i\)th cluster with the other clusters.
The change affects only the pairs with one point in the \(i\)th cluster and the other point in a different cluster,
and for every such pair the product of the two signs changes by at most \(2\) in absolute value; the signs on the other clusters need not follow the two patterns.
Let \(l\ne i\).
By (b), the points of the two clusters are at distance at least \(\max(c_i,c_l)/2\) from each other,
and by (d), the weights of the two clusters add up to at most \(2^{k+1}w_ic_i^2\) and \(2^{k+1}w_lc_l^2\).
Hence the interaction energy of the clusters \(i\) and \(l\) changes by at most
\[
 2\cdot2^{k+1}w_ic_i^2\cdot2^{k+1}w_lc_l^2\cdot\frac{4}{\max(c_i,c_l)^2}
 \ \le\ 2^{2k+5}\,w_iw_l\,c_i^2 .
\]
in absolute value. Summing over \(l\ne i\), we see that the interaction energy of the \(i\)th cluster with the other clusters increases by at most \(2^{2k+5}w_iWc_i^2\).

By (h3), the decrease is at least
\(\dfrac{w_i^2c_i^2}{2(k!)^2h^2}=2^{2k+5}w_i^2W^2c_i^2\),
which is positive. Since \(m\ge2\), we have \(W>w_i\ge1\), so \(w_iW>1\), and the decrease is strictly larger than the upper bound \(2^{2k+5}w_iWc_i^2\) for the increase.
Hence the energy strictly decreases, a contradiction.
Therefore all components of \(z\) are equal; denoting their common value by \(s_i\), we obtain \(\sigma_{ij}=s_i\,\sgn(d_j)\).
\end{proof}

Proposition~\ref{prop:lock} does not say which of \(s_i=1\) and \(s_i=-1\) gives the smaller energy;
this depends on the other clusters, and Sections~\ref{subsec:equal} and~\ref{subsec:threshold} show how the minimal energy depends on \(s\).

\subsection{The interaction energy of two clusters}\label{subsec:equal}
By Proposition~\ref{prop:lock}, it suffices to consider sign vectors of the form \(\sigma_{ij}=s_i\,\sgn(d_j)\);
for \(s=(s_1,\ldots,s_m)\in\{-1,1\}^m\) we denote this sign vector by \(\sigma(s)\). By (c), \(u_{ij}\sigma_{ij}=w_is_iP_{ij}\).
When this is substituted into \eqref{eq:signenergy}, the terms belonging to two points of the same cluster contain \(s_i^2=1\),
so the internal energies add up to a number \(E_0\) independent of \(s\),
and the interaction energy of the clusters \(i\) and \(l\) equals \(w_iw_ls_is_l\gamma_{il}\), where \(\gamma_{il}\) is independent of \(s\) as well. That is,
\begin{equation}
 E(\sigma(s))=E_0+\sum_{1\le i<l\le m}w_iw_l\,s_is_l\,\gamma_{il},
 \label{eq:Es}
\end{equation}
where
\[
 E_0=\sum_{i=1}^m w_i^2\sum_{j<j'}\frac{P_{ij}P_{ij'}}{(t_{ij}-t_{ij'})^2},\qquad
 \gamma_{il}=\sum_{j=0}^k\sum_{j'=0}^k\frac{P_{ij}P_{lj'}}{(t_{ij}-t_{lj'})^2}\quad(i<l).
\]
If every \(\gamma_{il}\) in \eqref{eq:Es} were equal to a common value \(\gamma\),
then, by \((\sum_iw_is_i)^2=\sum_iw_i^2+2\sum_{i<l}w_iw_ls_is_l\),
the energy would be equal to \(E_0+\frac\gamma2[(\sum_iw_is_i)^2-\sum_iw_i^2]\): the last term is fixed, and the first one is zero exactly when the two groups of integers have equal sums,
so that the existence of a partition could be read off from the minimal energy.
Proposition~\ref{prop:K} shows that every \(\gamma_{il}\) is close to the number \(\gamma\) defined before \eqref{eq:gamma}.

\begin{lemma}[Partial fractions]\label{lem:pf}
Let \(g\ne0\) and let \(x\) be a real number. For every real number \(y\) different from all \(x+jg\) (\(0\le j\le k\)),
\begin{equation}
 \sum_{j=0}^k\frac{d_j}{y-x-jg}=\frac{(-1)^k\,k!\,g^k}{\prod_{j=0}^k(y-x-jg)} .
 \label{eq:pf}
\end{equation}
\end{lemma}

\begin{proof}
Multiply both sides by \(\prod_j(y-x-jg)\). The left-hand side becomes the polynomial
\(\pi(y)=\sum_jd_j\prod_{j'\ne j}(y-x-j'g)\), whose degree in \(y\) is at most \(k\). At \(y=x+jg\) only the \(j\)th term remains:
\[
 \pi(x+jg)=d_j\prod_{j'\ne j}(j-j')g
 =(-1)^j\binom kj\cdot g^k\cdot j!\,(k-j)!\,(-1)^{k-j}=(-1)^k\,k!\,g^k .
\]
A polynomial of degree at most \(k\) that takes the same value at \(k+1\) distinct points is constant.
\end{proof}

To define \(\gamma\), let
\[
 \mu_1=\sum_{j=0}^k\frac{d_j}{r_j},\quad
 \mu_2=\sum_{j=0}^k\frac{d_j}{r_j^2},\quad
 \mu_3=\sum_{j=0}^k\frac{d_j}{r_j^3},\qquad
 \nu_1=\sum_{j=0}^k\frac1{r_j},\quad \nu_2=\sum_{j=0}^k\frac1{r_j^2}.
\]
Taking \(x=0\) and \(g=-h\) in \eqref{eq:pf}, we get for \(y>0\) that
\(\sum_jd_j/(y+jh)=k!\,h^k/\prod_j(y+jh)\).
Evaluating at \(y=1\), and then differentiating both sides once and twice with respect to \(y\) and evaluating at \(y=1\), we obtain successively
\begin{equation}
 \mu_1=\frac{k!\,h^k}{\prod_jr_j},\qquad
 \mu_2=\mu_1\nu_1,\qquad
 \mu_3=\tfrac12\,\mu_1\,(\nu_1^2+\nu_2).
 \label{eq:mu}
\end{equation}
Define \(\gamma=\mu_1\mu_2\). Since \(1\le r_j\le2\) by (a), we have \(\prod_jr_j\le2^{k+1}\),
\((k+1)/2\le\nu_1\le k+1\) and \(\nu_2\le\nu_1\), so that, by \eqref{eq:mu},
\begin{equation}
 \gamma=\mu_1^2\nu_1\ \ge\ \Bigl(\frac{k!\,h^k}{2^{k+1}}\Bigr)^2\frac{k+1}{2}
 \ \ge\ 2^{-2k-3}h^{2k}>0,
 \qquad
 \frac{\mu_3}{\mu_2}=\frac12\Bigl(\nu_1+\frac{\nu_2}{\nu_1}\Bigr)\le\frac{k+2}{2}.
 \label{eq:gamma}
\end{equation}

\begin{prop}[Estimate of \(\gamma_{il}\)]\label{prop:K}
For all \(1\le i<l\le m\), \(\;|\gamma_{il}-\gamma|\le\dfrac{\gamma}{4W^2}\).
\end{prop}

\begin{proof}
Fix \(i<l\), and for \(y\ge c_l\) let \(F(y)=\sum_jd_j/(y-t_{ij})\). We compute the sum over the \(i\)th cluster in closed form and then sum over the points of the \(l\)th cluster.
By the identity \(\dfrac{1}{r_j(y-c_ir_j)}=\dfrac1y\Bigl(\dfrac1{r_j}+\dfrac{c_i}{y-c_ir_j}\Bigr)\),
\[
 \sum_j\frac{P_{ij}}{y-t_{ij}}
 =c_i^2F(y)+\sum_j\frac{d_j}{r_j(y-t_{ij})}
 =\frac{\mu_1}{y}+\Bigl(c_i^2+\frac{c_i}{y}\Bigr)F(y).
\]
Differentiating with respect to \(y\) and changing the sign, we get
\begin{equation}
 \sum_j\frac{P_{ij}}{(y-t_{ij})^2}
 =\frac{\mu_1}{y^2}-\Bigl[\Bigl(c_i^2+\frac{c_i}{y}\Bigr)F(y)\Bigr]'.
 \label{eq:inner}
\end{equation}

Now take \(y=t_{lj'}\) in \eqref{eq:inner}, multiply by \(P_{lj'}\) and sum over \(j'\).
By the definition of \(\gamma_{il}\), the left-hand side becomes \(\gamma_{il}\), and, by \eqref{eq:points}, the first term on the right gives
\[
 \mu_1\sum_{j'}\frac{P_{lj'}}{t_{lj'}^2}
 =\mu_1\sum_{j'}\frac{d_{j'}\,(c_l^2+1/r_{j'})}{c_l^2\,r_{j'}^2}
 =\mu_1\Bigl(\mu_2+\frac{\mu_3}{c_l^2}\Bigr)=\gamma+\frac{\mu_1\mu_3}{c_l^2}.
\]
By \eqref{eq:gamma} and \(c_l^{-2}=h^{8l}\le h^8\),
\(\;0<\dfrac{\mu_1\mu_3}{c_l^2}=\gamma\,\dfrac{\mu_3}{\mu_2}\,c_l^{-2}\le\dfrac{k+2}{2}\,\gamma h^8\).

To bound the contribution of the second term, we take \(x=c_i\) and \(g=c_ih\) in Lemma~\ref{lem:pf} and get
\(F(y)=(-1)^kk!\,(c_ih)^k/\prod_j(y-t_{ij})\).
For \(y\ge c_l\ge4c_i\) (see (a)) we have \(y-t_{ij}\ge y-2c_i\ge y/2\) by (b); together with \(k!\,h^k\le1\) from (h1), this gives
\[
 |F(y)|\le\frac{2^{k+1}c_i^k}{y^{k+1}},\qquad
 |F'(y)|=|F(y)|\sum_j\frac1{y-t_{ij}}\le\frac{2(k+1)}{y}\,|F(y)| .
\]
Since \(c_i\ge1\) and \(y\ge1\), we have \(c_i/y\le c_i^2\), and therefore
\[
 \Bigl|\Bigl[\Bigl(c_i^2+\frac{c_i}{y}\Bigr)F\Bigr]'\Bigr|
 \le\frac{c_i}{y^2}|F|+\Bigl(c_i^2+\frac{c_i}{y}\Bigr)|F'|
 \le\frac{c_i^2}{y}|F|+\frac{4(k+1)c_i^2}{y}|F|
 \le\frac{5(k+1)\,2^{k+1}c_i^{k+2}}{y^{k+2}} .
\]
Taking \(y=t_{lj'}\ge c_l\), multiplying by \(|P_{lj'}|\), summing over \(j'\) and using (d),
we see that the contribution of the second term is at most
\[
 2^{k+1}c_l^2\cdot\frac{5(k+1)\,2^{k+1}c_i^{k+2}}{c_l^{k+2}}
 =5(k+1)\,2^{2k+2}\,c_i^2\Bigl(\frac{c_i}{c_l}\Bigr)^k .
\]
in absolute value. Here \(c_i^2(c_i/c_l)^k=h^{4k(l-i)-8i}\le h^{4k-8(m-1)}=h^{2k+8}\), because \(l-i\ge1\), \(i\le m-1\) and \(k=4m\).
Since \(h^{2k}\le2^{2k+3}\gamma\) by \eqref{eq:gamma}, the contribution of the second term is at most \(5(k+1)\,2^{4k+5}\gamma h^8\) in absolute value.

Combining the two bounds with (h4), we obtain
\[
 |\gamma_{il}-\gamma|\le\Bigl[\frac{k+2}{2}+5(k+1)\,2^{4k+5}\Bigr]\gamma h^8
 \le(k+2)\,2^{5k+8}\gamma h^8\le\frac{\gamma}{4W^2}. \qedhere
\]
\end{proof}

\subsection{The choice of \texorpdfstring{\(\theta\)}{theta} and \texorpdfstring{\(\delta\)}{delta}}\label{subsec:threshold}
If all \(\gamma_{il}\) were equal to \(\gamma\), the minimal energies with and without a partition would differ by at least \(\gamma/2\).
The threshold \(\theta\) is placed in the middle of this gap, and the error caused by the differences \(\gamma_{il}-\gamma\) is at most \(\gamma/8\) in total.
\begin{prop}[The first step of the reduction]\label{prop:gap}
Let
\[
 \theta=E_0-\frac{\gamma}{2}\sum_{i=1}^m w_i^2+\frac{\gamma}{4},\qquad \delta=\frac{\gamma}{8}.
\]
Then \eqref{eq:gap} holds: \(E_*\le\theta-\delta\) if a partition exists, and \(E_*\ge\theta+\delta\) if no partition exists.
\end{prop}

\begin{proof}
By Proposition~\ref{prop:K} and \(\sum_{i<l}w_iw_l\le W^2/2\), we have
\(\sum_{i<l}w_iw_l\,|\gamma_{il}-\gamma|\le\gamma/8\).
Moreover, \(\sum_{i<l}w_iw_ls_is_l=\frac12\bigl[(\sum_iw_is_i)^2-\sum_iw_i^2\bigr]\).
Substituting into \eqref{eq:Es}, we get for every \(s\in\{-1,1\}^m\) that
\begin{equation}
 \Bigl|\,E(\sigma(s))-E_0-\frac{\gamma}{2}\Bigl[\Bigl(\sum_iw_is_i\Bigr)^2-\sum_iw_i^2\Bigr]\Bigr|
 \le\frac{\gamma}{8}.
 \label{eq:Eformula}
\end{equation}
If a partition exists, take \(s\) with \(\sum_iw_is_i=0\). By \eqref{eq:Eformula},
\(E_*\le E(\sigma(s))\le E_0-\frac\gamma2\sum_iw_i^2+\frac\gamma8=\theta-\delta\).

If no partition exists, take a sign vector \(\sigma\) of minimal energy. By Proposition~\ref{prop:lock},
\(\sigma=\sigma(s)\) for some \(s\). The number \(\sum_iw_is_i\) is a nonzero integer, so its square is at least \(1\).
By \eqref{eq:Eformula},
\(E_*=E(\sigma(s))\ge E_0-\frac\gamma2\sum_iw_i^2+\frac\gamma2-\frac\gamma8=\theta+\delta\).
\end{proof}

By Lemma~\ref{lem:bits1} in Appendix~\ref{app:bits}, the first step of the reduction can be carried out in polynomial time.
In particular, the sign problem itself is NP-hard: by Proposition~\ref{prop:gap}, a partition exists if and only if \(E_*\le\theta\),
so deciding whether \(E_*\le\theta\) for given rational positions, weights and a rational number \(\theta\) is NP-hard.

\section{Second step: from the sign problem to problem \texorpdfstring{\eqref{eq:P}}{(1.1)}}\label{sec:bridge}
In this section, in Section~\ref{sec:composition} and in Appendix~\ref{app:bridge}, the letters \(A\) and \(B\) denote the block diagonal matrices defined in \eqref{eq:matrices} below,
and not the data of a quadratic assignment problem as in Section~1.

\subsection{A \texorpdfstring{\(3\times3\)}{3x3} orthogonal matrix that encodes a sign}\label{sec:template}
In the second step, the sign of every point is represented by an orthogonal matrix \(Q\) of order three.
To this end we define two numbers \(v(Q)\) and \(\phi(Q)\ge0\) such that \(\phi(Q)\) is positive and grows with the distance of \(v(Q)\) from the interval \([-1,1]\)
when \(v(Q)\) lies outside this interval, while both \(v(Q)=-1\) and \(v(Q)=1\) are attained with \(\phi(Q)=0\).
The matrices with \(\phi=0\) and \(v=\pm1\) then represent the signs \(\pm1\).

We write \(\diag(\cdots)\) for the diagonal matrix with the indicated diagonal entries, and \(\|Z\|_F\) and \(\|Z\|_2\) for the Frobenius norm and the spectral norm of a matrix \(Z\).
For a real number \(v\), \(\dist(v,[-1,1])\) is the distance from \(v\) to the interval \([-1,1]\).

Let \(C=\diag(0,1,2)\). For an orthogonal matrix \(Q\in O(3)\) write \(x=Q_{11}\) and define
\[
 \phi(Q)=\tr(CQCQ^\top)+4x,\qquad v(Q)=4x+3 .
\]
Since \(-1\le x\le1\), we always have \(v(Q)\in[-1,7]\).
The two terms of \(\phi(Q)\) correspond to the two terms of \eqref{eq:P}: \(\tr(CQCQ^\top)\) to the quadratic term, and \(4x\) to the linear term.

\begin{lemma}[Properties of \(\phi\) and \(v\)]\label{lem:template}
\textup{(i)} For all \(Q\in O(3)\), \(\phi(Q)\ge\dfrac{\dist(v(Q),[-1,1])^2}{16}\).

\textup{(ii)} There are \(Q_-,Q_+\in O(3)\) such that \(\phi(Q_-)=\phi(Q_+)=0\), \(v(Q_-)=-1\), \(v(Q_+)=1\).
\end{lemma}

\begin{proof}
\textup{(i)} Let \(Z\) be the lower right \(2\times2\) block of \(Q\), and let \(D_0=\diag(1,\sqrt2)\). Expanding term by term,
\[
 \tr(CQCQ^\top)=Q_{22}^2+2Q_{23}^2+2Q_{32}^2+4Q_{33}^2=\|D_0ZD_0\|_F^2 .
\]
Let \(\xi=(Q_{12},Q_{13})^\top\). The second and third columns of \(Q\) are orthonormal, that is, \(Z^\top Z=I_2-\xi\xi^\top\);
the first row of \(Q\) is a unit vector, that is, \(|\xi|^2=1-x^2\).
The two eigenvalues of \(I_2-\xi\xi^\top\) are \(1\) and \(1-|\xi|^2=x^2\),
so the two singular values of \(Z\) are \(1\) and \(|x|\); in particular, \(\|Z\|_2=1\) and \(|\det Z|=|x|\).

Let \(\lambda=\|D_0ZD_0\|_2\), the larger singular value of \(D_0ZD_0\).
Since \(\|D_0\|_2=\sqrt2\), we have \(\lambda\le2\|Z\|_2=2\).
Since \(Z=D_0^{-1}(D_0ZD_0)D_0^{-1}\) and \(\|D_0^{-1}\|_2=1\), we have \(1=\|Z\|_2\le\lambda\).
The product of the two singular values of \(D_0ZD_0\) is \(|\det(D_0ZD_0)|=2|x|\), so the other singular value is \(2|x|/\lambda\). Hence
\begin{equation}
 \phi(Q)=\lambda^2+\frac{4x^2}{\lambda^2}+4x=\Bigl(\lambda+\frac{2x}{\lambda}\Bigr)^2,
 \qquad 1\le\lambda\le2 .
 \label{eq:phisq}
\end{equation}
If \(x\le-1/2\), then \(v(Q)\in[-1,1]\), the right-hand side of (i) is zero, and \(\phi(Q)\ge0\) by \eqref{eq:phisq}.
If \(x\ge-1/2\), then \(\dist(v(Q),[-1,1])=v(Q)-1=4(x+\frac12)\), and
\[
 \lambda+\frac{2x}{\lambda}=\frac{2}{\lambda}\Bigl(x+\frac{\lambda^2}{2}\Bigr)\ \ge\ x+\frac12\ \ge\ 0,
\]
where \(2/\lambda\ge1\) and \(\lambda^2/2\ge1/2\) were used. Squaring and using \eqref{eq:phisq}, we obtain \(\phi(Q)\ge(x+\frac12)^2\), which is (i).

\textup{(ii)} Take
\[
 Q_-=\begin{pmatrix}-1&0&0\\0&0&1\\0&1&0\end{pmatrix},\qquad
 Q_+=\begin{pmatrix}-1/2&0&-\sqrt3/2\\0&1&0\\\sqrt3/2&0&-1/2\end{pmatrix}.
\]
Both matrices have orthonormal columns. The values of \(x\) are \(-1\) and \(-1/2\), so the values of \(v\) are \(-1\) and \(1\).
The values of \(\tr(CQCQ^\top)\) are \(2+2=4\) and \(1+4\cdot\frac14=2\), so the values of \(\phi\) are \(4-4=0\) and \(2-2=0\).
\end{proof}

\subsection{The matrix data}\label{subsec:data}
We number the \(N\) points of Section~\ref{sec:points} by \(1,\ldots,N\) and denote the position and the weight of the \(\alpha\)th point by \(t_\alpha\) and \(u_\alpha\). For \(\alpha\ne\beta\) let
\[
 \Delta_{\alpha\beta}=t_\alpha-t_\beta,\qquad
 J_{\alpha\beta}=\frac{u_\alpha u_\beta}{\Delta_{\alpha\beta}^2},
\]
so that the energy \eqref{eq:signenergy} reads \(E(\sigma)=\sum_{\alpha<\beta}J_{\alpha\beta}\sigma_\alpha\sigma_\beta\).
Choose an integer \(L\ge\max(16,3N)\) such that all \(|t_\alpha|\le L\), \(u_\alpha\le L\) and \(|\Delta_{\alpha\beta}|^{-1}\le L\);
thus \(L\) bounds the size of all data.
Let \(T\ge L^{20}\) be an integer, to be fixed in Section~\ref{sec:composition}.

Every point corresponds to three coordinates, so the vectors below have \(3N\) components and the matrices have order \(3N\);
we partition them into \(N\) subvectors of length three and into \(N\times N\) blocks of size \(3\times3\), respectively.
The \((\alpha,\beta)\) block corresponds to the coordinates of the \(\alpha\)th and the \(\beta\)th point,
and \(\diag_\alpha(\cdot)\) denotes the block diagonal matrix whose \(\alpha\)th diagonal block is the matrix in parentheses.

Let \(e_1=(1,0,0)^\top\), let \(C=\diag(0,1,2)\) be as in Section~\ref{sec:template}, and define
\begin{equation}
 \begin{gathered}
 D=\diag_\alpha(t_\alpha I_3),\qquad A=\diag_\alpha(u_\alpha C),\qquad B=\diag_\alpha(C),\\
 H=TD+A,\qquad K=-TD+B,\\
 b_\alpha=u_\alpha e_1,\qquad
 a_\alpha=\Bigl(2+\frac{3}{T^2}\sum_{\beta\ne\alpha}\frac{u_\beta}{\Delta_{\alpha\beta}^2}\Bigr)e_1 ,
 \end{gathered}
 \label{eq:matrices}
\end{equation}
where \(a_\alpha,b_\alpha\in\RR^3\) are the \(\alpha\)th subvectors of \(a,b\in\RR^{3N}\).
This is an instance of \eqref{eq:P} of order \(n=3N\) with diagonal matrices \(H,K\); its objective is \(f_T(Y)=\tr(HYKY^\top)+2a^\top Yb\), \(Y\in O(3N)\).

\subsection{Two estimates}
We now relate the minimum of \(f_T\) to the minimal energy \(E_*\) in two steps:
Proposition~\ref{prop:bridge} reduces the minimization over all \(Y\) to block diagonal orthogonal matrices,
and Proposition~\ref{prop:signs} reduces the latter to \(E_*\).

For a block diagonal orthogonal matrix \(Q=\diag_\alpha(Q_\alpha)\), whose diagonal blocks \(Q_\alpha\) are orthogonal matrices of order three,
let \(x_\alpha=(Q_\alpha)_{11}\) and \(v_\alpha=4x_\alpha+3\), so that \(\phi(Q_\alpha)=\tr(CQ_\alpha CQ_\alpha^\top)+4x_\alpha\), and define
\begin{align}
 \Phi_T(Q)&=\sum_\alpha u_\alpha\,\phi(Q_\alpha)
   +\frac{1}{2T^2}\sum_{\alpha<\beta}J_{\alpha\beta}\,v_\alpha v_\beta ,\label{eq:PhiT}\\
 C_T&=-T^2\tr(D^2)+T\tr\bigl(D(B-A)\bigr)
   -\frac{1}{T^2}\sum_{\alpha<\beta}\frac{4(u_\alpha^2+u_\beta^2)+\frac92u_\alpha u_\beta}{\Delta_{\alpha\beta}^2}.
   \label{eq:CT}
\end{align}
The second term of \(\Phi_T(Q)\) is the energy \(E\) with the signs \(\sigma_\alpha\) replaced by the numbers \(v_\alpha\) and with an additional factor \(1/(2T^2)\),
and \(C_T\) depends only on the data.

Since \(T\) is large, the terms \(\pm TD\) in \(H,K\) force the minimizers of the objective to be nearly block diagonal, so that every point \(\alpha\) corresponds to an orthogonal matrix \(Q_\alpha\) of order three.
The matrix \(C\) in \(A,B\) produces \(u_\alpha\tr(CQ_\alpha CQ_\alpha^\top)\) on the \(\alpha\)th diagonal block,
and the vector \(b_\alpha=u_\alpha e_1\) together with the part \(2e_1\) of \(a_\alpha\) produces \(4u_\alpha x_\alpha\); the two terms add up to \(u_\alpha\phi(Q_\alpha)\).
Different blocks by themselves only produce terms containing \(x_\alpha x_\beta\); the part of \(a_\alpha\) with the factor \(1/T^2\)
completes them to the form \(v_\alpha v_\beta=(4x_\alpha+3)(4x_\beta+3)\), up to a constant that is absorbed in \(C_T\).

\begin{prop}[Reduction to block diagonal matrices]\label{prop:bridge}
Let \(T\ge L^{20}\). Then
\[
 \Bigl|\min_{Y\in O(3N)}f_T(Y)-C_T-\min_{Q}\Phi_T(Q)\Bigr|\le\frac{L^{20}}{T^3},
\]
where \(Q\) ranges over the block diagonal orthogonal matrices.
\end{prop}
The proof is given in Appendix~\ref{app:bridge}. The off-diagonal blocks of \(Y\) are penalized by the terms \(\pm TD\):
the \((\alpha,\beta)\) block enters the objective through a quadratic cost with coefficient \(T^2\Delta_{\alpha\beta}^2\) and through a linear term.
Completing the square in each off-diagonal block inverts this coefficient and produces the second term of \(\Phi_T\), whose weights are proportional to \(1/(T^2\Delta_{\alpha\beta}^2)\).

\begin{prop}[Reduction to the minimal energy]\label{prop:signs}
Let \(T\ge L^{20}\). Then
\(\;\Bigl|\min_{Y\in O(3N)}f_T(Y)-C_T-\dfrac{E_*}{2T^2}\Bigr|\le\dfrac{L^{23}}{T^3}\).
\end{prop}

\begin{proof}
We first show that
\begin{equation}
 \frac{E_*}{2T^2}-\frac{49L^{10}}{T^4}\ \le\ \min_Q\Phi_T(Q)\ \le\ \frac{E_*}{2T^2}.
 \label{eq:Phibounds}
\end{equation}
For the right inequality, take a sign vector \(\sigma\) of minimal energy.
Let \(Q_\alpha=Q_-\) if \(\sigma_\alpha=-1\), and \(Q_\alpha=Q_+\) if \(\sigma_\alpha=1\).
By Lemma~\ref{lem:template}(ii), \(\phi(Q_\alpha)=0\) and \(v_\alpha=\sigma_\alpha\), so \(\Phi_T(Q)=E_*/(2T^2)\).

For the left inequality, let \(Q\) be an arbitrary block diagonal orthogonal matrix.
Let \(\bar v_\alpha\) be the number in the interval \([-1,1]\) closest to \(v_\alpha\) (so \(\bar v_\alpha=v_\alpha\) if \(v_\alpha\) itself lies in the interval),
and let \(\zeta_\alpha=|v_\alpha-\bar v_\alpha|=\dist(v_\alpha,[-1,1])\).
Since \(|v_\alpha|\le7\) (Section~\ref{sec:template}) and \(|\bar v_\beta|\le1\),
\(|v_\alpha v_\beta-\bar v_\alpha\bar v_\beta|
 =|v_\alpha(v_\beta-\bar v_\beta)+\bar v_\beta(v_\alpha-\bar v_\alpha)|\le7(\zeta_\alpha+\zeta_\beta)\).
Multiplying this inequality by \(J_{\alpha\beta}\), summing over all pairs of points, collecting the terms according to \(\alpha\), and using
\(\sum_{\beta\ne\alpha}u_\beta/\Delta_{\alpha\beta}^2\le N\cdot L\cdot L^2\le L^4\) (by the choice of \(L\) in Section~\ref{subsec:data}), we obtain
\[
 \Bigl|\sum_{\alpha<\beta}J_{\alpha\beta}(v_\alpha v_\beta-\bar v_\alpha\bar v_\beta)\Bigr|
 \le7\sum_\alpha\zeta_\alpha u_\alpha\sum_{\beta\ne\alpha}\frac{u_\beta}{\Delta_{\alpha\beta}^2}
 \le7L^4\sum_\alpha u_\alpha\zeta_\alpha .
\]
By Lemma~\ref{lem:template}(i), \(\phi(Q_\alpha)\ge\zeta_\alpha^2/16\). Hence
\[
 \Phi_T(Q)\ \ge\ \frac{1}{2T^2}\sum_{\alpha<\beta}J_{\alpha\beta}\bar v_\alpha\bar v_\beta
 +\sum_\alpha u_\alpha\Bigl(\frac{\zeta_\alpha^2}{16}-\frac{7L^4}{2T^2}\,\zeta_\alpha\Bigr)
 \ \ge\ \frac{1}{2T^2}\sum_{\alpha<\beta}J_{\alpha\beta}\bar v_\alpha\bar v_\beta-\frac{49L^{10}}{T^4}.
\]
In the last step we completed the square for every \(\zeta_\alpha\),
\(\dfrac{\zeta_\alpha^2}{16}-\dfrac{7L^4}{2T^2}\zeta_\alpha
 =\Bigl(\dfrac{\zeta_\alpha}{4}-\dfrac{7L^4}{T^2}\Bigr)^2-\dfrac{49L^8}{T^4}\ge-\dfrac{49L^8}{T^4}\);
and used \(\sum_\alpha u_\alpha\le NL\le L^2\).

It remains to show that
\(\sum_{\alpha<\beta}J_{\alpha\beta}\bar v_\alpha\bar v_\beta\ge E_*\) whenever every \(\bar v_\alpha\) lies in \([-1,1]\).
When the other \(\bar v_\beta\) are kept fixed, this sum is an affine function of \(\bar v_\alpha\),
so replacing \(\bar v_\alpha\) by a suitable one of the numbers \(-1\) and \(1\) does not increase the sum.
Doing this for every \(\alpha\) in turn, we end with every \(\bar v_\alpha\) equal to \(1\) or \(-1\), that is, with a sign vector \(\sigma\),
and the value of the sum is then \(E(\sigma)\ge E_*\). This proves \eqref{eq:Phibounds}.

By \eqref{eq:Phibounds} and Proposition~\ref{prop:bridge},
\[
 \Bigl|\min f_T-C_T-\frac{E_*}{2T^2}\Bigr|\le\frac{L^{20}}{T^3}+\frac{49L^{10}}{T^4}\le\frac{L^{23}}{T^3}. \qedhere
\]
\end{proof}

\section{Proof of Theorem~\texorpdfstring{\ref{thm:main}}{1.1}}\label{sec:composition}
Let positive integers \(w_1,\ldots,w_m\) with \(m\ge2\) be given. We compute the points of Section~\ref{sec:points},
the numbers \(\theta\) and \(\delta\) of Proposition~\ref{prop:gap} and an integer \(L\) as in Section~\ref{sec:bridge}, and let
\begin{equation}
 T=\bigl\lceil L^{30}(1+\delta^{-1})\bigr\rceil,\qquad \tau=C_T+\frac{\theta}{2T^2}.
 \label{eq:Ttau}
\end{equation}
Here \(C_T\) is the constant in \eqref{eq:CT}.
With \(H,K,a,b\) defined by \eqref{eq:matrices}, the reduction outputs the instance \((H,K,a,b,\tau)\) of \eqref{eq:P}; its objective is \(f_T\).

This \(T\) satisfies \(T\ge L^{20}\) and \(L^{23}/T^3\le\delta/(4T^2)\), because \(T\ge L^{30}/\delta\ge4L^{23}/\delta\) (recall that \(L\ge16\)).
By Propositions~\ref{prop:gap} and~\ref{prop:signs},
\begin{align*}
 \text{a partition exists}\ &\Longrightarrow\
 \min f_T\le C_T+\frac{\theta-\delta}{2T^2}+\frac{L^{23}}{T^3}\le\tau-\frac{\delta}{4T^2}<\tau,\\
 \text{no partition exists}\ &\Longrightarrow\
 \min f_T\ge C_T+\frac{\theta+\delta}{2T^2}-\frac{L^{23}}{T^3}\ge\tau+\frac{\delta}{4T^2}>\tau .
\end{align*}
Hence a partition exists if and only if \(\min f_T\le\tau\), that is, the two instances have the same answer.
In other words, the minimum lies at least \(\delta/(4T^2)\) below \(\tau\) if a partition exists, and at least \(\delta/(4T^2)\) above \(\tau\) otherwise.

By Lemma~\ref{lem:bits2} in Appendix~\ref{app:bits}, the reduction runs in polynomial time, and its output consists of rational numbers.

It remains to check the additional properties in Theorem~\ref{thm:main}. By \eqref{eq:matrices}, the three diagonal entries of the \(\alpha\)th block of \(H\) are
\(Tt_\alpha,\ Tt_\alpha+u_\alpha,\ Tt_\alpha+2u_\alpha\), and they are distinct because \(u_\alpha>0\).
The numbers \(Tt_\alpha\) of different blocks differ by at least \(T/L>4L\), whereas the three diagonal entries of one block differ from \(Tt_\alpha\) by at most \(2u_\alpha\le2L\);
hence all diagonal entries of \(H\) are pairwise distinct.
The same argument applies to \(K\), whose \(\alpha\)th block has the diagonal entries \(-Tt_\alpha,\ -Tt_\alpha+1,\ -Tt_\alpha+2\).
Finally, neither \(a\) nor \(b\) is the zero vector, so \(ab^\top\) has rank exactly \(1\).

Since \textsc{Partition} is NP-complete, this proves Theorem~\ref{thm:main}. \qed

\section{Fixed vectors and the relaxation \texorpdfstring{\eqref{eq:OE}}{(1.2)}}\label{sec:fixed}
In this section \(A\) and \(B\) again denote the data of a quadratic assignment problem, as in Section~1.

We first recall the projection of Hadley, Rendl, and Wolkowicz.
Let \(V\in\RR^{n\times(n-1)}\) have orthonormal columns that span \(e^\perp\).
By~\cite[Lemma~3.1]{HRW92}, a matrix \(X\in O(n)\) satisfies \(Xe=e\) if and only if
\(X=\frac1n ee^\top+VYV^\top\) for some \(Y\in O(n-1)\), and substituting this into the objective gives
\begin{equation}
 \tr(AXBX^\top)=\tr(HYKY^\top)+2a^\top Yb+\frac{(e^\top Ae)(e^\top Be)}{n^2},
 \label{eq:projected}
\end{equation}
\[
 H=V^\top AV,\qquad K=V^\top BV,\qquad a=\frac{1}{\sqrt n}\,V^\top Ae,\qquad b=\frac{1}{\sqrt n}\,V^\top Be .
\]
This is \eqref{eq:fix} for \(q=e/\sqrt n\) and \(P=[q,V]\), with \(\alpha\beta=(e^\top Ae)(e^\top Be)/n^2\).
Thus every instance of \eqref{eq:OE} is, up to an additive constant, an instance of \eqref{eq:P} of order \(n-1\).
For rational \(A\) and \(B\), however, the data \(H,K,a,b\) are irrational in general, and the proof of Corollary~\ref{cor:OE} needs the opposite direction:
instances of \eqref{eq:P} must be written in the form \eqref{eq:OE} with rational \(A\) and \(B\).
This is done in three steps. Section~\ref{subsec:fixed} fixes a coordinate vector instead of \(e\),
Section~\ref{subsec:padding} shows how to raise the order of an instance of \eqref{eq:P} to a perfect square minus one,
and Section~\ref{subsec:OE} passes from the coordinate vector to \(e\) by a reflection with rational entries.

\subsection{Proof of Corollary~\texorpdfstring{\ref{cor:fixed}}{1.2}}\label{subsec:fixed}
Let \(H,K,a,b\) be the data of an instance of \eqref{eq:P} of order \(n\), and let \(\mathrm{opt}_1\) be the minimum of
\(f(Y)=\tr(HYKY^\top)+2a^\top Yb\) over \(Y\in O(n)\). Let
\[
 A'=\begin{pmatrix}0&a^\top\\a&H\end{pmatrix},\qquad
 B'=\begin{pmatrix}0&b^\top\\b&K\end{pmatrix},\qquad
 q=(1,0,\ldots,0)^\top\in\RR^{n+1},
\]
and let \(\mathrm{opt}_2\) be the minimum of \(\tr(A'XB'X^\top)\) over the matrices \(X\in\RR^{(n+1)\times(n+1)}\)
that satisfy \(X^\top X=I_{n+1}\) and \(Xq=q\); such matrices are called feasible.

By \eqref{eq:fix}, applied with \(n+1\) in place of \(n\), with this \(q\) and with \(P=I\) (so that \(\alpha=\beta=0\)),
the feasible matrices are exactly the matrices \(X=\diag(1,Y)\) with \(Y\in O(n)\), and \(\tr(A'XB'X^\top)=f(Y)\) for each of them. Hence \(\mathrm{opt}_1=\mathrm{opt}_2\).
Therefore, with the same \(\tau\), the decision problem for \((A',B',q,\tau)\) has the same answer as the decision problem for \((H,K,a,b,\tau)\);
the construction uses rational data only and raises the order by one.
Finally, as noted in Section~1, for \(X\in O(n+1)\) the constraint \(Xq=q\) is equivalent to \(X_{11}=1\).
Hence \(\mathrm{opt}_2\) is also the minimum of \(\tr(A'XB'X^\top)\) over the matrices \(X\in O(n+1)\) with \(X_{11}=1\),
and Corollary~\ref{cor:fixed} follows from Theorem~\ref{thm:main}. \qed

\subsection{A padding lemma}\label{subsec:padding}
The construction of Section~\ref{subsec:fixed} fixes the coordinate vector \(q\). To replace \(q\) by the normalized all-ones vector with rational data,
the order of the matrices must be a perfect square. The following lemma makes it possible to increase the order of an instance of \eqref{eq:P}.
For a real symmetric matrix \(M\), \(\lambda_{\max}(M)\) and \(\lambda_{\min}(M)\) denote its largest and its smallest eigenvalue.

\begin{lemma}[Padding]\label{lem:padding}
Let \(H,K\in\RR^{n\times n}\) be symmetric, let \(a,b\in\RR^n\), let \(p\ge1\) be an integer, and let \(\bar h,\underline k\) be real numbers with
\[
 \bar h\ge\lambda_{\max}(H),\qquad \underline k\le\lambda_{\min}(K).
\]
Define
\[
 H^+=\begin{pmatrix}H&0\\0&\bar h\,I_p\end{pmatrix},\qquad
 K^+=\begin{pmatrix}K&0\\0&\underline k\,I_p\end{pmatrix},\qquad
 a^+=\begin{pmatrix}a\\0\end{pmatrix},\qquad
 b^+=\begin{pmatrix}b\\0\end{pmatrix}.
\]
Then
\[
 \min_{Y\in O(n+p)}\bigl[\tr(H^+YK^+Y^\top)+2(a^+)^\top Yb^+\bigr]
 =\min_{Y\in O(n)}\bigl[\tr(HYKY^\top)+2a^\top Yb\bigr]+p\,\bar h\,\underline k .
\]
\end{lemma}

\begin{proof}
Let \(H_0=H-\bar h\,I_n\) and \(K_0=K-\underline k\,I_n\). By the assumption on \(\bar h\) and \(\underline k\), the matrices \(-H_0\) and \(K_0\) are positive semidefinite.
For \(Z\in\RR^{n\times n}\) define
\[
 g(Z)=\tr(H_0ZK_0Z^\top)+2a^\top Zb .
\]

We first show that \(g\) is concave. Let \(M_1\) and \(M_2\) be the positive semidefinite square roots of \(-H_0\) and of \(K_0\). Then
\[
 \tr(H_0ZK_0Z^\top)=-\tr(M_1M_1ZM_2M_2Z^\top)=-\|M_1ZM_2\|_F^2 .
\]
The map \(Z\mapsto M_1ZM_2\) is linear, so \(Z\mapsto\|M_1ZM_2\|_F^2\) is convex, and \(g\) is the sum of a concave function and a linear function.

Next we express both objectives by \(g\).
Let \(Y\in O(n)\). Writing \(H=\bar h\,I_n+H_0\) and \(K=\underline k\,I_n+K_0\), and using \(YY^\top=Y^\top Y=I_n\), we get
\(\tr(HYKY^\top)=n\,\bar h\,\underline k+\bar h\tr(K_0)+\underline k\tr(H_0)+\tr(H_0YK_0Y^\top)\), that is,
\begin{equation}
 \tr(HYKY^\top)+2a^\top Yb=c_0+g(Y),\qquad c_0=n\,\bar h\,\underline k+\bar h\tr(K_0)+\underline k\tr(H_0).
 \label{eq:pad1}
\end{equation}
Now let \(Y\in O(n+p)\), and let \(Z\) be the upper left \(n\times n\) block of \(Y\).
We have \(H^+=\bar h\,I_{n+p}+\diag(H_0,0)\) and \(K^+=\underline k\,I_{n+p}+\diag(K_0,0)\), where the zero blocks have order \(p\).
Expanding in the same way, and observing that
\(\tr\bigl(\diag(H_0,0)\,Y\diag(K_0,0)\,Y^\top\bigr)=\tr(H_0ZK_0Z^\top)\) and \((a^+)^\top Yb^+=a^\top Zb\), we get
\begin{equation}
 \tr(H^+YK^+Y^\top)+2(a^+)^\top Yb^+=c_0+p\,\bar h\,\underline k+g(Z).
 \label{eq:pad2}
\end{equation}

Finally we compare the two minima.
Let \(\mathcal Z\) be the set of the upper left \(n\times n\) blocks of the matrices in \(O(n+p)\).
If \(Y_0\in O(n)\), then \(\diag(Y_0,I_p)\in O(n+p)\); hence \(O(n)\subseteq\mathcal Z\).
Every \(Z\in\mathcal Z\) satisfies \(\|Z\|_2\le1\): for \(x\in\RR^n\), the vector \(Zx\) consists of the first \(n\) components of \(Y\binom{x}{0}\), whose length is \(\|x\|\).
We claim that every matrix \(Z\in\RR^{n\times n}\) with \(\|Z\|_2\le1\) is a convex combination of orthogonal matrices;
this is the known fact that the convex hull of \(O(n)\) is the unit ball of the spectral norm~\cite[Section~1]{SPW15}, and we include the short argument.
Indeed, let \(Z=U_1\diag(\varsigma_1,\ldots,\varsigma_n)\,U_2^\top\) be a singular value decomposition, with \(U_1,U_2\in O(n)\) and \(0\le\varsigma_i\le1\).
For \(\epsilon=(\epsilon_1,\ldots,\epsilon_n)\in\{-1,1\}^n\) let
\[
 \vartheta_\epsilon=\prod_{i=1}^n\frac{1+\epsilon_i\varsigma_i}{2}.
\]
Then \(\vartheta_\epsilon\ge0\), \(\sum_\epsilon\vartheta_\epsilon=1\) and \(\sum_\epsilon\vartheta_\epsilon\,\epsilon_i=\varsigma_i\) for every \(i\), so that
\[
 Z=\sum_{\epsilon\in\{-1,1\}^n}\vartheta_\epsilon\,U_1\diag(\epsilon_1,\ldots,\epsilon_n)\,U_2^\top ,
\]
and every matrix \(U_1\diag(\epsilon_1,\ldots,\epsilon_n)\,U_2^\top\) is orthogonal. Since \(g\) is concave,
\[
 g(Z)\ \ge\ \sum_{\epsilon}\vartheta_\epsilon\,g\bigl(U_1\diag(\epsilon_1,\ldots,\epsilon_n)\,U_2^\top\bigr)\ \ge\ \min_{Y\in O(n)}g(Y).
\]
Together with \(O(n)\subseteq\mathcal Z\), this shows that \(\min_{Z\in\mathcal Z}g(Z)=\min_{Y\in O(n)}g(Y)\).
By \eqref{eq:pad2}, the minimum on the left-hand side of the lemma equals \(c_0+p\,\bar h\,\underline k+\min_{Z\in\mathcal Z}g(Z)\);
by \eqref{eq:pad1}, the minimum over \(O(n)\) on the right-hand side equals \(c_0+\min_{Y\in O(n)}g(Y)\). This proves the lemma.
\end{proof}

\subsection{Proof of Corollary~\texorpdfstring{\ref{cor:OE}}{1.3}}\label{subsec:OE}
Let \((H,K,a,b,\tau)\) be an instance of the problem of Theorem~\ref{thm:main}, of order \(n_0\), with diagonal matrices \(H,K\),
and let \(f(Y)=\tr(HYKY^\top)+2a^\top Yb\).
Let \(j\) be the least positive integer with \(j^2\ge n_0+1\). Then \(j\ge2\) and \(j^2\le4(n_0+1)\). Put
\[
 n=j^2,\qquad p=n-1-n_0\ \ge\ 0 .
\]

We first pad the instance. If \(p\ge1\), let \(\bar h\) be the largest diagonal entry of \(H\) and \(\underline k\) the smallest diagonal entry of \(K\);
since \(H\) and \(K\) are diagonal, these are \(\lambda_{\max}(H)\) and \(\lambda_{\min}(K)\).
Let \(H^+,K^+,a^+,b^+\) be as in Lemma~\ref{lem:padding}. If \(p=0\), let \(H^+=H\), \(K^+=K\), \(a^+=a\), \(b^+=b\), and read \(p\,\bar h\,\underline k\) as \(0\).
In both cases the data \(H^+,K^+,a^+,b^+\) are rational and of order \(n-1\), and by Lemma~\ref{lem:padding}
\begin{equation}
 \min_{Y\in O(n-1)}\bigl[\tr(H^+YK^+Y^\top)+2(a^+)^\top Yb^+\bigr]=\min_{Y\in O(n_0)}f(Y)+p\,\bar h\,\underline k .
 \label{eq:OEstep1}
\end{equation}

Next we fix a coordinate vector. Let \(A',B'\in\QQ^{n\times n}\) be the matrices of Section~\ref{subsec:fixed} formed from \(H^+,K^+,a^+,b^+\),
and let \(e_1=(1,0,\ldots,0)^\top\in\RR^n\). By Section~\ref{subsec:fixed}, the minimum of \(\tr(A'X'B'X'^\top)\) over the matrices \(X'\in O(n)\) with \(X'e_1=e_1\)
is equal to the left-hand side of \eqref{eq:OEstep1}.

Finally we pass from the coordinate vector to \(e\) by a reflection with rational entries. Let \(e\in\RR^n\) be the all-ones vector, and let
\[
 y=e_1-\frac1j\,e,\qquad \Omega=I_n-\frac{j}{j-1}\,yy^\top .
\]
Since \(y^\top y=\bigl(1-\frac1j\bigr)^2+\frac{n-1}{j^2}=\frac{2(j-1)}{j}\), we have \(\Omega=I_n-\frac{2}{y^\top y}\,yy^\top\); that is, \(\Omega\) is the reflection in the hyperplane orthogonal to \(y\).
Hence \(\Omega\) is symmetric and orthogonal, and \(\Omega^2=I_n\); its entries are rational. Since \(y^\top e_1=\frac{j-1}{j}\),
\[
 \Omega e_1=e_1-y=\frac1j\,e .
\]
Define
\[
 A=\Omega A'\Omega,\qquad B=\Omega B'\Omega .
\]
These are symmetric matrices in \(\QQ^{n\times n}\). The map \(X'\mapsto X=\Omega X'\Omega\) is a bijection of \(O(n)\) onto itself, and
\(\tr(AXBX^\top)=\tr(A'X'B'X'^\top)\) because \(\Omega^2=I_n\).
Moreover, \(Xe=j\,\Omega X'\Omega\,\Omega e_1=j\,\Omega X'e_1\) and \(e=j\,\Omega e_1\), so \(Xe=e\) if and only if \(X'e_1=e_1\).
Consequently, by the previous step and \eqref{eq:OEstep1},
\[
 \min\bigl\{\tr(AXBX^\top):X\in O(n),\ Xe=e\bigr\}=\min_{Y\in O(n_0)}f(Y)+p\,\bar h\,\underline k .
\]
Hence the instance \((A,B,\tau+p\,\bar h\,\underline k)\) of the problem of Corollary~\ref{cor:OE} has the same answer as the given instance \((H,K,a,b,\tau)\).

It remains to check the running time. The order \(n=j^2\) is at most \(4(n_0+1)\). The entries in the first row and in the first column of \(\Omega\) are \(1/j\), and the remaining entries are \(1-\frac{1}{j(j-1)}\) on the diagonal and \(-\frac{1}{j(j-1)}\) elsewhere;
thus \(j(j-1)\le n\) is a common denominator of all entries.
Every entry of \(A\) and of \(B\) is a sum of \(n^2\) products of three rational numbers of polynomial bit length;
by Lemma~\ref{lem:sums}, \(A\), \(B\) and \(\tau+p\,\bar h\,\underline k\) are computed in polynomial time.
Corollary~\ref{cor:OE} now follows from Theorem~\ref{thm:main}. \qed

\begin{remark}\label{rem:V}
The construction is consistent with the projection \eqref{eq:projected}.
Let \(V\in\QQ^{n\times(n-1)}\) consist of the last \(n-1\) columns of \(\Omega\). Then \(V^\top V=I_{n-1}\) and \(V^\top e=0\),
so the columns of \(V\) form an orthonormal basis of \(e^\perp\), and for the matrices \(A,B\) constructed in the proof of Corollary~\ref{cor:OE}
\[
 \begin{gathered}
 V^\top AV=H^+,\qquad V^\top BV=K^+,\qquad \frac1{\sqrt n}V^\top Ae=a^+,\qquad \frac1{\sqrt n}V^\top Be=b^+,\\
 e^\top Ae=e^\top Be=0 .
 \end{gathered}
\]
Thus the instances of \eqref{eq:OE} constructed in the proof are exactly those whose projected form \eqref{eq:projected}
is the padded instance of \eqref{eq:P}, with a vanishing additive constant.
\end{remark}

\section{Conclusion}\label{sec:conclusion}

We showed that adding a rank-one linear term makes orthogonal trace
minimization NP-hard even when both quadratic factors are rational
diagonal matrices with simple spectra. We used this result to prove
NP-hardness of orthogonal trace minimization with \(X_{11}=1\) and of
the orthogonal QAP relaxation that retains the row-sum equations.
We also formally verified the central equivalence in the reduction
from \textsc{Partition} in Lean~4 with Mathlib.\footnote{The
theorem \href{https://github.com/cswindows2010-sudo/rankone-lean-verified/blob/c741b3518946a913fc6d20e9ab71fc01e6e20cb6/RankOne/Goal.lean}{\texttt{partition\_iff\_matrix}}
at commit \texttt{c741b351} certifies this equivalence for the
constructed instances.} Open questions concern
strong NP-hardness and polynomial-time approximability of
\eqref{eq:P}, as well as membership in NP for the three decision
problems studied here.

\appendix
\section{Proof of Proposition~\texorpdfstring{\ref{prop:bridge}}{4.2}}\label{app:bridge}
Let \(T\ge L^{20}\). We use the notation of Section~\ref{sec:bridge}. In addition, the \((\alpha,\beta)\) block of a matrix \(R\) of order \(3N\) is denoted by \(R_{\alpha\beta}\),
and the block diagonal matrix obtained from \(R\) by replacing all off-diagonal blocks by zero is denoted by \(R_d\); the same subscripts are used for other matrices, for example \(G_d\).
For two matrices \(G,R\) of the same size, \(\langle G,R\rangle=\tr(G^\top R)\), and \(\|\cdot\|\) is the Euclidean norm of a vector.

By the choice of \(L\),
\[
 \begin{gathered}
 \|D\|_2\le L,\qquad \|A\|_2\le2L,\qquad \|B\|_2=2,\qquad \|a\|\le2L,\qquad \|b\|\le L^2,\\
 L^{-1}\le|\Delta_{\alpha\beta}|\le2L,\qquad 2\sqrt{3N}\le L .
 \end{gathered}
\]
Here \(\|a\|\le2L\) holds because, by \eqref{eq:matrices}, every subvector satisfies \(|a_\alpha|\le2+3L^4/T^2\le3\) and \(3\sqrt N\le2L\);
and \(\|b\|=(\sum_\alpha u_\alpha^2)^{1/2}\le\sqrt N\,L\le L^2\).

For a block diagonal orthogonal matrix \(Q\), let
\[
 \tilde b=Qb,\qquad G=a\tilde b^\top-\tilde b a^\top,\qquad
 M(Q)=\sum_{\alpha<\beta}\frac{\|G_{\alpha\beta}\|_F^2}{\Delta_{\alpha\beta}^2}.
\]
The matrix \(G\) is skew-symmetric, and \(\|G\|_F\le2\|a\|\|b\|\le4L^3\), so \(M(Q)\le L^2\cdot\frac12\|G\|_F^2\le8L^8\).
Let \(S\) be the matrix with \(S_{\alpha\alpha}=0\) and \(S_{\alpha\beta}=-G_{\alpha\beta}/(T^2\Delta_{\alpha\beta}^2)\) (\(\alpha\ne\beta\)); it is skew-symmetric as well.
For a matrix \(R\) of order \(3N\), define
\[
 \pen(R)=\frac12\,T^2\sum_{\alpha\ne\beta}\Delta_{\alpha\beta}^2\,\|R_{\alpha\beta}\|_F^2 .
\]
By the definition of \(S\), \(\pen(S)=M(Q)/T^2\).

\emstep{Outline of the proof.} By the identity \eqref{eq:keyid} of Step~1, for a block diagonal orthogonal matrix \(Q\), \(Y=VQ\) and \(R=V-I\),
the difference \(f_T(Y)-f_T(Q)\) equals \(\pen(R-S)-\pen(S)\) plus a remainder \(\omega\).
If \(R\) could be chosen freely, the choice \(R=S\) would give the main part \(\pen(R-S)-\pen(S)\) the value \(-\pen(S)=-M(Q)/T^2\);
but for \(S\ne0\) we have \((I+S)^\top(I+S)=I+S^\top S\ne I\), so that \(I+S\) is not orthogonal.
We therefore prove a lower bound for every orthogonal matrix \(Y\) (Step~2), using polar decompositions of the diagonal blocks; this bound does not require \(V\) to be close to \(I\).
We then prove an upper bound at \(Y=VQ\), where \(V\) is the Cayley transform of \(S\) (Step~3).
Step~4 shows that \(f_T(Q)-M(Q)/T^2\) equals \(C_T+\Phi_T(Q)\) up to a small quantity, and Step~5 combines the estimates.

\emstep{Step 1: an identity and an inequality.}
Let \(Q\) be a block diagonal orthogonal matrix, let \(V\) be an arbitrary orthogonal matrix of order \(3N\), and let \(Y=VQ\), \(R=V-I\).
We define \(\omega\) by the identity on the left and prove the bound on the right:
\begin{equation}
 f_T(Y)-f_T(Q)+\pen(S)=\pen(R-S)+\omega,\qquad
 |\omega|\le L^4T\bigl(\|R_d\|_F+\|R\|_F^2\bigr).
 \label{eq:keyid}
\end{equation}
The proof has four parts. Expand \(\tr(HYKY^\top)\) as
\(-T^2\tr(DYDY^\top)+T\tr(DYBY^\top)-T\tr(AYDY^\top)+\tr(AYBY^\top)\).

(1) The \(\alpha\)th diagonal block of \(D\) is \(t_\alpha I_3\), so the block diagonal matrix \(Q\) commutes with \(D\). Hence
\(-T^2[\tr(DYDY^\top)-\tr(DQDQ^\top)]=T^2[\tr(D^2)-\tr(DVDV^\top)]=\frac12T^2\|DV-VD\|_F^2\).
The \((\alpha,\beta)\) block of \(DV-VD\) is \(\Delta_{\alpha\beta}V_{\alpha\beta}\),
and \(V_{\alpha\beta}=R_{\alpha\beta}\) for \(\alpha\ne\beta\). So this term equals \(\pen(R)\).

(2) The change of the linear term is \(2a^\top(Y-Q)b=2a^\top R\tilde b\).
Since \(V\) is orthogonal, \(R+R^\top=-RR^\top\). Hence
\(\langle G,R\rangle=a^\top R\tilde b-a^\top R^\top\tilde b=2a^\top R\tilde b+a^\top RR^\top\tilde b\), that is,
\(2a^\top R\tilde b=\langle G,R\rangle-a^\top RR^\top\tilde b\).

(3) By the definition of \(S\), \(-T^2\Delta_{\alpha\beta}^2S_{\alpha\beta}=G_{\alpha\beta}\), so
\(\pen(R-S)=\pen(R)+\sum_{\alpha\ne\beta}\langle G_{\alpha\beta},R_{\alpha\beta}\rangle+\pen(S)\).
Moreover, \(\langle G,R\rangle=\sum_{\alpha\ne\beta}\langle G_{\alpha\beta},R_{\alpha\beta}\rangle+\langle G_d,R_d\rangle\).
Adding (1) and (2):
\(\pen(R)+2a^\top R\tilde b=\pen(R-S)-\pen(S)+\langle G_d,R_d\rangle-a^\top RR^\top\tilde b\).

(4) The remaining three trace terms. Let \(U_1,U_2\) be block diagonal symmetric matrices, and let \(\tilde U_2=QU_2Q^\top\) (again block diagonal, with the same norm).
From \(Y=VQ\) and \(V=I+R\),
\(\tr(U_1YU_2Y^\top)-\tr(U_1QU_2Q^\top)
 =\tr\bigl(U_1(R\tilde U_2+\tilde U_2R^\top+R\tilde U_2R^\top)\bigr)\).
The matrix \(\tilde U_2U_1\) is block diagonal, so \(\tr(U_1R\tilde U_2)=\tr(\tilde U_2U_1R)\) depends only on \(R_d\),
and its absolute value is at most \(\|\tilde U_2U_1\|_F\|R_d\|_F\le\sqrt{3N}\,\|U_1\|_2\|U_2\|_2\|R_d\|_F\);
\(U_1\tilde U_2\) is block diagonal too, so \(\tr(U_1\tilde U_2R^\top)\) depends only on \(R_d\) as well,
and its absolute value is at most \(\|U_1\tilde U_2\|_F\|R_d\|_F\le\sqrt{3N}\,\|U_1\|_2\|U_2\|_2\|R_d\|_F\);
finally, \(|\tr(U_1R\tilde U_2R^\top)|\le\|U_1\|_2\|U_2\|_2\|R\|_F^2\).
Using \(2\sqrt{3N}\le L\), the absolute value of this difference of traces is at most \(\|U_1\|_2\|U_2\|_2\,(L\|R_d\|_F+\|R\|_F^2)\).

In summary, \(\omega\) equals \(\langle G_d,R_d\rangle-a^\top RR^\top\tilde b\)
plus the three differences of traces for \((U_1,U_2)=(D,B),(A,D),(A,B)\), multiplied by \(T,-T,1\), respectively.
Here \(|\langle G_d,R_d\rangle|\le4L^3\|R_d\|_F\) and \(|a^\top RR^\top\tilde b|\le2L^3\|R\|_F^2\). The sum of the coefficients of \(\|R_d\|_F\) is at most \(4L^3+2L^2T+2L^3T+4L^2\),
and the sum of the coefficients of \(\|R\|_F^2\) is at most \(2L^3+2LT+2L^2T+4L\); both are at most \(L^4T\). This is \eqref{eq:keyid}.

\emstep{Step 2: the lower bound.} Let \(Y\in O(3N)\) be arbitrary. For every diagonal block \(Y_{\alpha\alpha}\) take a polar decomposition:
choose \(Q_\alpha\in O(3)\) such that \(Y_{\alpha\alpha}=(Y_{\alpha\alpha}Y_{\alpha\alpha}^\top)^{1/2}Q_\alpha\)
(if \(Y_{\alpha\alpha}\) is singular, \(Q_\alpha\) is not unique, and any choice will do).
Let \(Q=\diag_\alpha(Q_\alpha)\), \(V=YQ^\top\), \(R=V-I\).
Then \(V_{\alpha\alpha}=(Y_{\alpha\alpha}Y_{\alpha\alpha}^\top)^{1/2}\) is symmetric positive semidefinite;
since it is a block of the orthogonal matrix \(V\), its spectral norm is at most \(1\), so its eigenvalues lie in \([0,1]\).
Let \(\kappa^2=\sum_{\alpha\ne\beta}\|R_{\alpha\beta}\|_F^2\).
The \((\alpha,\alpha)\) block of \(VV^\top=I\) gives \(\sum_\beta V_{\alpha\beta}V_{\alpha\beta}^\top=I_3\),
so \(\sum_\alpha\tr(I_3-V_{\alpha\alpha}^2)=\kappa^2\).
A number in \([0,1]\) is not smaller than its square, so \(\tr(V_{\alpha\alpha})\ge\tr(V_{\alpha\alpha}^2)\),
and therefore \(\sum_\alpha\tr(I_3-V_{\alpha\alpha})\le\kappa^2\).
The matrix \(I_3-V_{\alpha\alpha}\) is positive semidefinite, so its Frobenius norm is at most its trace;
moreover, \(\|R\|_F^2=\|V-I\|_F^2=2\tr(I-V)\). Hence
\[
 \|R_d\|_F\le\sum_\alpha\tr(I_3-V_{\alpha\alpha})\le\kappa^2,\qquad
 \|R\|_F^2=2\sum_\alpha\tr(I_3-V_{\alpha\alpha})\le2\kappa^2 .
\]
By \eqref{eq:keyid}, \(|\omega|\le3L^4T\kappa^2\). Moreover, \(\pen(R)\ge\frac12T^2L^{-2}\kappa^2\),
so \(|\omega|\le\eta\,\pen(R)\), where \(\eta=6L^6/T\le\frac12\).
The squared Frobenius norm of the sum of two matrices is at most twice the sum of their squared Frobenius norms;
applying this block by block to \(R=(R-S)+S\) gives \(\pen(R)\le2\pen(R-S)+2\pen(S)\). Substituting into \eqref{eq:keyid}:
\[
 f_T(Y)-f_T(Q)+\pen(S)\ \ge\ (1-2\eta)\,\pen(R-S)-2\eta\,\pen(S)\ \ge\ -2\eta\,\pen(S).
\]
Since \(\pen(S)=M(Q)/T^2\le8L^8/T^2\),
\begin{equation}
 f_T(Y)\ \ge\ f_T(Q)-\frac{M(Q)}{T^2}-\frac{L^{18}}{T^3}.
 \label{eq:lower}
\end{equation}

\emstep{Step 3: the upper bound.} Let \(Q\) be an arbitrary block diagonal orthogonal matrix, and take
\(V=(I+\frac12S)(I-\frac12S)^{-1}\) (the Cayley transform of \(S\)).
The two factors commute, and \((I+\frac12S)^\top=I-\frac12S\) because \(S\) is skew-symmetric; hence \(V^\top V=I\), that is, \(V\) is orthogonal.
Since \((I-\frac12S)^\top(I-\frac12S)=I+\frac14S^\top S\), and this matrix minus \(I\) is positive semidefinite, the inverse exists and \(\|(I-\frac12S)^{-1}\|_2\le1\).
Let \(\rho=L^6/T^2\). Since \(\|S\|_F\le L^2\|G\|_F/T^2\le4L^5/T^2\le\rho\),
\[
 R=V-I=S\bigl(I-\tfrac12S\bigr)^{-1},\quad \|R\|_F\le\rho;\qquad
 R-S=\tfrac12S^2\bigl(I-\tfrac12S\bigr)^{-1},\quad \|R-S\|_F\le\tfrac12\rho^2 .
\]
The diagonal blocks of \(S\) are zero, so \(R_d=(R-S)_d\) and \(\|R_d\|_F\le\frac12\rho^2\).
Moreover, \(\pen(R-S)\le\frac12T^2(2L)^2\|R-S\|_F^2\le\frac12L^2T^2\rho^4\).
Substituting into \eqref{eq:keyid},
\begin{equation}
 f_T(VQ)\ \le\ f_T(Q)-\frac{M(Q)}{T^2}+\frac12L^2T^2\rho^4+2L^4T\rho^2
 \ \le\ f_T(Q)-\frac{M(Q)}{T^2}+\frac{L^{18}}{T^3}.
 \label{eq:upper}
\end{equation}

\emstep{Step 4: evaluation of \(f_T(Q)-M(Q)/T^2\).}
Let \(a^{(0)}\in\RR^{3N}\) be the vector all of whose subvectors are \(2e_1\), let \(M^{(0)}(Q)\) be the quantity obtained by replacing \(a\) with \(a^{(0)}\) in the definition of \(M(Q)\),
and denote the corresponding matrix \(G\) by \(G^{(0)}\). By \eqref{eq:matrices}, \(\|a-a^{(0)}\|\le\sqrt N\cdot3L^4/T^2\le L^5/T^2\),
so \(\|G-G^{(0)}\|_F\le2\|a-a^{(0)}\|\|b\|\le2L^7/T^2\). Moreover, \(\|G\|_F+\|G^{(0)}\|_F\le8L^3\). Therefore
\begin{equation}
 |M(Q)-M^{(0)}(Q)|\le L^2\cdot\tfrac12\bigl(\|G\|_F+\|G^{(0)}\|_F\bigr)\|G-G^{(0)}\|_F\le\frac{8L^{12}}{T^2}.
 \label{eq:MM0}
\end{equation}
We have \(G^{(0)}_{\alpha\beta}=2u_\beta\,e_1(Q_\beta e_1)^\top-2u_\alpha\,(Q_\alpha e_1)e_1^\top\), and a direct computation gives
\(\|G^{(0)}_{\alpha\beta}\|_F^2=4(u_\alpha^2+u_\beta^2-2u_\alpha u_\beta x_\alpha x_\beta)\).

On the other hand, \(Q\) is block diagonal, and every diagonal block of \(D\) is a multiple of \(I_3\), so
\(\tr(DQDQ^\top)=\tr(D^2)\), \(\tr(DQBQ^\top)=\tr(DB)\), \(\tr(AQDQ^\top)=\tr(AD)\),
while \(\tr(AQBQ^\top)=\sum_\alpha u_\alpha\tr(CQ_\alpha CQ_\alpha^\top)\).
By \eqref{eq:matrices}, the linear term is \(2a^\top Qb=\sum_\alpha4u_\alpha x_\alpha+\dfrac{6}{T^2}\sum_{\alpha<\beta}J_{\alpha\beta}(x_\alpha+x_\beta)\). Hence
\begin{align*}
 f_T(Q)-\frac{M^{(0)}(Q)}{T^2}
 ={}&-T^2\tr(D^2)+T\tr\bigl(D(B-A)\bigr)+\sum_\alpha u_\alpha\phi(Q_\alpha)\\
 &+\frac1{T^2}\sum_{\alpha<\beta}\Bigl[J_{\alpha\beta}\bigl(8x_\alpha x_\beta+6(x_\alpha+x_\beta)\bigr)
 -\frac{4(u_\alpha^2+u_\beta^2)}{\Delta_{\alpha\beta}^2}\Bigr].
\end{align*}
Substituting \(\frac12v_\alpha v_\beta=8x_\alpha x_\beta+6(x_\alpha+x_\beta)+\frac92\) and comparing with \eqref{eq:PhiT} and \eqref{eq:CT}, we see that the right-hand side is exactly \(C_T+\Phi_T(Q)\). That is,
\begin{equation}
 f_T(Q)-\frac{M^{(0)}(Q)}{T^2}=C_T+\Phi_T(Q).
 \label{eq:value}
\end{equation}

\emstep{Step 5: conclusion.}
For every \(Y\in O(3N)\), by \eqref{eq:lower}, \eqref{eq:MM0}, \eqref{eq:value} (with the matrix \(Q\) of Step~2),
\[
 f_T(Y)\ \ge\ C_T+\Phi_T(Q)-\frac{8L^{12}}{T^4}-\frac{L^{18}}{T^3}
 \ \ge\ C_T+\min_Q\Phi_T(Q)-\frac{L^{20}}{T^3}.
\]
Conversely, the set of block diagonal orthogonal matrices is compact and \(\Phi_T\) is continuous, so \(\Phi_T\) attains its minimum.
Take a matrix \(Q\) that minimizes \(\Phi_T\), and then the matrix \(V\) of Step~3. By \eqref{eq:upper}, \eqref{eq:MM0}, \eqref{eq:value},
\[
 \min_Yf_T(Y)\ \le\ f_T(VQ)\ \le\ C_T+\min_Q\Phi_T(Q)+\frac{8L^{12}}{T^4}+\frac{L^{18}}{T^3}
 \ \le\ C_T+\min_Q\Phi_T(Q)+\frac{L^{20}}{T^3}.
\]
This proves Proposition~\ref{prop:bridge}. \qed

\section{Bit lengths}\label{app:bits}
All rational numbers are written as reduced fractions, and the binary digits of the numerator and of the denominator are counted separately.
Recall from Section~\ref{sec:route} that \(\operatorname{len}(w)\) is the total number of binary digits of \(w_1,\ldots,w_m\); then \(m\le\operatorname{len}(w)\) and \(\log_2W\le\operatorname{len}(w)+\log_2m\).

\begin{lemma}[Bit length of sums]\label{lem:sums}
Let \(r\ge1\) rational numbers be given, and suppose that the absolute value of the numerator and the positive denominator of each of them have at most \(\chi\) binary digits.
Then the numerator and the denominator of their sum, and of every partial sum, have at most \(r\chi+\lceil\log_2r\rceil+1\) binary digits each.
\end{lemma}

\begin{proof}
Use the product of all denominators as common denominator. It has at most \(r\chi\) digits, and after passing to it the absolute value of every numerator is smaller than \(2^{r\chi}\);
hence the absolute value of the sum of the numerators is smaller than \(r\cdot2^{r\chi}\). A partial sum is a sum of at most \(r\) of the numbers.
\end{proof}

\begin{lemma}[The first step]\label{lem:bits1}
The numbers \(t_{ij}\), \(u_{ij}\), \(\theta\) and \(\delta\) of Section~\ref{sec:points} have bit length polynomial in \(\operatorname{len}(w)\) and can be computed in time polynomial in \(\operatorname{len}(w)\).
\end{lemma}

\begin{proof}
The number of points is \(N=m(4m+1)\). By \eqref{eq:kh}, the number \(h^{-1}=2^{k+3}Wk!\) (\(k=4m\)) is an integer with \(O\bigl(k\log_2(k+1)+\log_2(W+1)\bigr)\) digits, and the numbers \(c_i=h^{-4i}\) (\(i\le m\)) are integers.
By the explicit formulas \eqref{eq:points} for \(t_{ij}\), \(P_{ij}\), \(u_{ij}\), the numerator and the denominator of every \(t\), \(P\), \(u\) have a number of digits that is polynomial in \(\operatorname{len}(w)\).
The sum \(E_0\) in \eqref{eq:Es} has only \(m\,k(k+1)/2\) terms, and \(\mu_1,\mu_2\) have \(k+1\) terms each; together with the formulas for \(\sum_iw_i^2\) and for \(\gamma,\theta,\delta\) in Section~\ref{sec:points}, and Lemma~\ref{lem:sums},
this shows that the bit lengths of all intermediate numbers and the number of arithmetic operations are polynomial in \(\operatorname{len}(w)\).
\end{proof}

\begin{lemma}[The second step]\label{lem:bits2}
The data \(H,K,a,b,\tau\) of Section~\ref{sec:composition} have bit length polynomial in \(\operatorname{len}(w)\) and can be computed in time polynomial in \(\operatorname{len}(w)\).
\end{lemma}

\begin{proof}
The numbers \(|t_\alpha-t_\beta|^{-1}\) are taken only for two distinct points, so they are defined; taking a reciprocal only interchanges numerator and denominator and adjusts the sign.
Comparing these numbers with \(16\), \(3N\), all \(|t_\alpha|\) and all \(u_\alpha\), and rounding the largest of them up to an integer, gives an integer \(L\) as required in Section~\ref{subsec:data}; by Lemma~\ref{lem:bits1}, its number of digits is polynomial in \(\operatorname{len}(w)\).
Since \(\delta>0\), \(\delta^{-1}\) has polynomial bit length as well; the number of digits of \(T\) is at most \(30\) times that of \(L\) plus that of \(1+\delta^{-1}\), and the ceiling in \eqref{eq:Ttau} is computed exactly by integer division.
Every nonzero component of \(a\) is a sum of at most \(N-1\) terms. Each of the two traces in \(C_T\) (see \eqref{eq:CT}) has at most \(3N\) terms, and the sum over pairs of points in \(C_T\) has at most \(N(N-1)/2\) terms.
By Lemma~\ref{lem:sums}, \(H,K,a,b,\tau\) are obtained by polynomially many operations on integers of polynomial bit length;
the matrices have order \(n=3N=3m(4m+1)\), so, including the time for writing down all entries, the whole construction takes time polynomial in \(\operatorname{len}(w)\).
\end{proof}

\end{document}